\documentclass[11pt]{article}

\usepackage[english]{babel}
\usepackage[T1]{fontenc}
\usepackage[utf8]{inputenc}
\usepackage{lmodern}
\usepackage{amsmath,amssymb,amsthm,mathtools,mathrsfs}
\usepackage{aliascnt}
\usepackage{esint}
\usepackage{geometry}
\usepackage{microtype}
\usepackage{enumitem}
\usepackage{booktabs}
\usepackage{csquotes}
\usepackage{xr-hyper}
\usepackage[hidelinks]{hyperref}
\usepackage[nameinlink,noabbrev]{cleveref}
\usepackage[backend=biber,style=numeric,sorting=nyt,giveninits=true,maxbibnames=999]{biblatex}
\DeclareNameAlias{author}{given-family}
\DeclareSourcemap{
  \maps[datatype=bibtex]{
    \map{\step[fieldsource=note,match=\regexp{^Prepublicación$},replace={Preprint}]}
    \map{\step[fieldsource=note,match=\regexp{^Prepublicación,\s+versión\s+1$},replace={Preprint, version 1}]}
    \map{\step[fieldsource=note,match=\regexp{^Manuscrito,\s+actualización\s+de\s+diciembre\s+de\s+2025,\s+problema\s+35$},replace={Manuscript, December 2025 update, Problem 35}]}
  }
}
\usepackage{titlesec}

\titleformat{\part}[block]
  {\normalfont\Large\bfseries}
  {}
  {0pt}
  {}

\newtheorem{theorem}{Theorem}[section]
\newaliascnt{proposition}{theorem}
\newtheorem{proposition}[proposition]{Proposition}
\aliascntresetthe{proposition}
\newaliascnt{lemma}{theorem}
\newtheorem{lemma}[lemma]{Lemma}
\aliascntresetthe{lemma}
\newaliascnt{corollary}{theorem}
\newtheorem{corollary}[corollary]{Corollary}
\aliascntresetthe{corollary}
\theoremstyle{definition}
\newaliascnt{definition}{theorem}
\newtheorem{definition}[definition]{Definition}
\aliascntresetthe{definition}
\newaliascnt{example}{theorem}
\newtheorem{example}[example]{Example}
\aliascntresetthe{example}
\theoremstyle{remark}
\newaliascnt{remark}{theorem}
\newtheorem{remark}[remark]{Remark}
\aliascntresetthe{remark}

\crefname{theorem}{Theorem}{Theorems}
\Crefname{theorem}{Theorem}{Theorems}
\crefname{proposition}{Proposition}{Propositions}
\Crefname{proposition}{Proposition}{Propositions}
\crefname{lemma}{Lemma}{Lemmas}
\Crefname{lemma}{Lemma}{Lemmas}
\crefname{corollary}{Corollary}{Corollaries}
\Crefname{corollary}{Corollary}{Corollaries}
\crefname{definition}{Definition}{Definitions}
\Crefname{definition}{Definition}{Definitions}
\crefname{example}{Example}{Examples}
\Crefname{example}{Example}{Examples}
\crefname{remark}{Remark}{Remarks}
\Crefname{remark}{Remark}{Remarks}
\crefname{question}{Question}{Questions}
\Crefname{question}{Question}{Questions}
\crefname{section}{Section}{Sections}
\Crefname{section}{Section}{Sections}

\title{Regularity and spectral structure of equilibrium measures for Fourier energies}
\author{Vicente Vergara\footnote{Departamento de Matemática, Facultad de Ciencias Físicas y Matemáticas, Universidad de Concepción, Concepción, Chile. \texttt{vvergaraa@udec.cl}}}
\date{}

\begin{document}
\maketitle

\begin{abstract}
We study the minimization of the Fourier energy $\int_{\mathbb R}|\xi|^\alpha|\widehat\mu(\xi)|^q\,\mathrm{d}\xi$ over probability measures on $[0,1]$, for $q>2$, $0\le\alpha<2q-2$, and for $\alpha=0$, $1<q\le2$. Using variations that preserve positivity, mass and support, we show that the equilibrium mass in an interval of length $h$ adjacent to either endpoint is comparable to $h^\beta$, where $\beta=(2+\alpha)/q$. We establish absolute continuity for $q<6+2\alpha$ and interior Sobolev regularity. If $2+\alpha<q<6+2\alpha$, the density belongs to $L^{r,\infty}\setminus L^r$, where $r=1/(1-\beta)$. On the critical line $\beta=1$, the equilibrium measure is uniform. If $\beta>1$, the density vanishes at the endpoints and has optimal global Hölder exponent $\beta-1$.

At large radii, the energy tail is comparable to $R^{-1}$. We prove that $\beta$ is the supremum of the admissible pointwise Fourier decay exponents and that the Fourier spectrum of the equilibrium measure is identically $2\beta$. For every $p>0$, the truncated critical moment $\int_{1\le|\xi|\le T}|\xi|^{p\beta-1}|\widehat\mu(\xi)|^p\,\mathrm{d}\xi$ is comparable to $\log T$ as $T\to\infty$. The critical spectral energies diverge for every positive value of the spectrum parameter. For each integer $k\ge1$, we have $\mu^{*k}\in H^s(\mathbb R)$ if and only if $s<k\beta-1/2$. The results are derived directly from minimality, without identifying the equilibrium measure with an unrestricted Paley--Wiener extremal. As a starting point, we establish an exact dual formula for Fourier capacities under general weight assumptions.
\end{abstract}

\begin{quote}

\end{quote}

\section{Introduction}\label{sec:introduccion}

In variational problems associated with Fourier capacities, the equilibrium measure minimizes an energy defined in the frequency domain. A fundamental question is what minimality implies about absolute continuity, mass concentration near the endpoints and regularity. We study this question for energies with homogeneous weights on an interval and show that a single critical exponent determines both mass concentration and Fourier decay.

Let $I=[0,1]$ and let $\mathcal P(I)$ denote the set of positive probability measures supported on $I$. We consider
\[
 M_{q,\alpha}=\min_{\mu\in\mathcal P(I)}\int_{\mathbb R}|\xi|^\alpha|\widehat\mu(\xi)|^q\,\mathrm{d}\xi,\qquad
 \widehat\mu(\xi)=\int_I e^{-2\pi ix\xi}\,\mathrm{d}\mu(x),
\]
where the weight is identically one if $\alpha=0$, in the parameter range
\[
 \mathcal A=\{(q,0):q>1\}\cup\{(q,\alpha):q>2,\ 0<\alpha<2q-2\}.
\]
The minimizer $\mu_{q,\alpha}$ exists and is unique by compactness and strict convexity (Proposition~\ref{prop:equilibrio-homogeneo}). We write $F=\widehat{\mu_{q,\alpha}}$, denote the density by $f=f_{q,\alpha}$ whenever it exists, and set
\[
 \beta=\frac{2+\alpha}{q}\in(0,2).
\]
In the unweighted case we use the abbreviations $M_q$, $\mu_q$, $F_q$ and $f_q$. Finite energy alone does not guarantee absolute continuity if $q>2$ and $\alpha=0$. The problem is to derive additional constraints from minimality within the class of positive measures.

\subsection*{Potential-theoretic background and Fourier extremal problems}

Hörmander's spaces $B_{p,k}$ \cite[Chapter II]{Hormander1963} describe regularity in terms of weighted Fourier norms. Maz'ya \cite[Problem 21, Section 4.8]{Mazya2018} formulates Fourier capacity for $k\equiv1$ and proposes developing the corresponding potential theory, in connection with nonlinear potential theory \cite{MazyaKhavin1972}. León and Vergara \cite{LeonVergara2026} extend the formulation to general weights. We begin by establishing an exact duality between capacity and minimization over probability measures (Theorem~\ref{thm:dualidad}), under the weight assumptions specified there, completing the bound in \cite[Proposition 2.5 and Corollary 4.4]{LeonVergara2026}. We study the homogeneous model above directly in terms of the energy, without invoking the abstract duality for inverse weights that are singular at the origin.

By Plancherel's theorem, the case $(q,\alpha)=(4,0)$ corresponds to minimizing $\|\mu*\mu\|_2^2$. Earlier formulations include Green's discrete additive energy problem \cite{Green2001} and the continuous formulation for nonnegative densities \cite[Problem 35]{GreenOpenProblems}. White \cite[Section 2]{White2024} states the existence and uniqueness of an extremal density; the extraction of a weakly convergent subsequence from a minimizing sequence in $L^1$ requires a uniform integrability argument. Körner's examples \cite[Theorem 2]{Korner2008} show that the autoconvolution can be regular even when the original measure is singular. Rechnitzer's certified bounds for the optimal constant \cite{Rechnitzer2026} address a complementary question. For $q=2m$, with $m\ge1$ an integer, the weighted energy is the square of the homogeneous Sobolev seminorm of order $\alpha/2$ of $\mu^{*m}$. Varying the weight thus changes how the energy penalizes high frequencies in the convolutions, rather than merely changing the minimum value.

The problem is related to point evaluation in spaces of entire functions of exponential type at most $\pi$. In the weighted case, this question also arises in the theory of Nikol'skii constants \cite{GorbachevDobrovolsky2018,GorbachevMartyanov2020,Gorbachev2021}. Exponential type at most $\pi$ means that for each $\varepsilon>0$ there is a constant $C_\varepsilon$ such that $|\Phi(z)|\le C_\varepsilon e^{(\pi+\varepsilon)|z|}$. Let $m_{q,\alpha}^{PW}$ denote the infimum of $\int |\xi|^\alpha|\Phi(\xi)|^q\,\mathrm{d}\xi$ over such functions satisfying $\Phi(0)=1$. Centering the interval gives $m_{q,\alpha}^{PW}\le M_{q,\alpha}$. Equality is equivalent to the existence of an extremal whose inverse Fourier transform is a positive distribution. By the Paley--Wiener theorem \cite{BrevigEtAl2024}\cite[Section 7.3]{Hormander2003}, this is a measure supported on $[-1/2,1/2]$, with mass one by normalization. Finite weighted energy implies $\Phi\in L^q(\mathbb R)$, by continuity near the origin and the weighted integrability away from it.

In the case $\alpha=0$, Brevig, Chirre, Ortega-Cerdà and Seip \cite[Theorem 3.6 and Corollary 3.9]{BrevigEtAl2024} characterize the point evaluation extremal in $PW^q$ (the entire functions of that type whose restriction to the real line belongs to $L^q$) by an orthogonality condition. Bondarenko, Ortega-Cerdà and Seip \cite[Corollary 1.2]{BondarenkoEtAl2026} obtain a profile for its Fourier transform which, in the coordinates of $I$, takes the form
\[
 A(q)(\sin(\pi x))^{2/q-1}+h_q(x),\qquad 0<x<1,
\]
where $A(q)>0$ and $h_q$ is supported on $I$ and belongs to every $H^s(\mathbb R)$ with $s<2/q+1/2$. A proof of nonnegativity of the inverse Fourier transform for all $q>1$ is announced as forthcoming in \cite[pp. 2--3]{BondarenkoEtAl2026}. If that positivity holds, the two extremals coincide, yielding absolute continuity for all $q>1$ and a pointwise description finer than our mass estimates. This description does not determine the structure of the equilibrium as the weight varies. Our method works directly in the class of positive measures, without relying on identification with the point evaluation extremal or on the distribution of its zeros.

\subsection*{The critical scale and main results}

\emph{Mass concentration and transition in endpoint behavior.} Throughout $\mathcal A$, Theorem~\ref{thm:frontera-q} establishes
\begin{equation}\label{eq:intro-masa}
 \mu_{q,\alpha}([0,h])=\mu_{q,\alpha}([1-h,1])\asymp_{q,\alpha}h^\beta,\qquad h\downarrow0.
\end{equation}
If $\beta<1$, the ratio $\mu_{q,\alpha}([0,h])/h$ diverges; if $\beta=1$, the minimizer is the uniform measure (Proposition~\ref{prop:uniforme-critica}); if $1<\beta<2$, the density vanishes at the endpoints and has optimal global Hölder exponent $\beta-1$. For fixed $q>2$, the transition occurs at $\alpha=q-2$. The mass estimate neither presupposes a density nor implies a pointwise asymptotic formula.

\emph{Regularity and integrability of the density.} We establish absolute continuity if $q<6+2\alpha$, together with interior Sobolev regularity (Corollaries~\ref{cor:absoluta-q} and \ref{cor:interior-subcuadratico-q}). If $2+\alpha<q<6+2\alpha$, Proposition~\ref{prop:integrabilidad-q} determines the critical integrability exponent $r=1/(1-\beta)$:
\[
 f\in L^{r,\infty}(I)\setminus L^r(I),\qquad
 f\in L^t(I)\ \Longleftrightarrow\ t<r\quad(1\le t\le\infty).
\]
We also obtain two-sided estimates for the distribution function of $f$ and the truncated integral at the critical exponent, as well as a pointwise upper bound if $2+\alpha<q<3+\alpha$ (Corollary~\ref{cor:cota-puntual-q}). The stated ranges for absolute continuity and interior Sobolev regularity are sufficient, not claimed to be sharp.

\emph{Fourier decay and spectral structure.} Proposition~\ref{prop:saturacion-q} shows that the energy tail and the distribution function of the modulus of the Fourier transform satisfy sharp two-sided estimates:
\[
 \int_{|\xi|\ge R}|\xi|^\alpha|F|^q\,\mathrm{d}\xi\asymp R^{-1},\qquad
 |\{\xi:|F(\xi)|>t\}|\asymp t^{-1/\beta}\quad(t\downarrow0).
\]
Theorem~\ref{thm:decaimiento-q} establishes that $\beta$ is the supremum of the pointwise decay exponents of $F$: for every $\varepsilon>0$ we have $|F(\xi)|\le C_{q,\alpha,\varepsilon}(1+|\xi|)^{-\beta+\varepsilon}$. For $q>2$ only a logarithmic loss is needed; on the critical line, the uniform measure attains the optimal exponent without loss. In terms of Fraser's Fourier spectrum \cite{Fraser2024}, which interpolates between pointwise decay and Sobolev regularity, Theorem~\ref{thm:espectro-q} gives
\[
 \dim_F^\theta\mu_{q,\alpha}=2\beta\quad(0\le\theta\le1),\qquad
 \mathcal J_{2\beta,\theta}(\mu_{q,\alpha})=\infty\quad(0<\theta\le1).
\]
For measures, the Fourier spectrum is not capped at the ambient dimension. For every $(q,\alpha)\in\mathcal A$, Proposition~\ref{prop:momentos-todos-q} shows that the truncated critical moments of every positive finite order are comparable to $\log T$ as $T\to\infty$.

The Fourier decay and critical moment estimates, together with the convolution identity, imply that for every integer $k\ge1$ we have (Corollary~\ref{cor:sobolev-convoluciones-q})
\[
 \mu_{q,\alpha}^{*k}\in H^s(\mathbb R)\quad\Longleftrightarrow\quad s<k\beta-\tfrac12.
\]
This global threshold is sharp. In particular, in the classical problem there exists an extremal density that does not belong to $L^2$, and its autoconvolution belongs to every $H^s$ with $s<1/2$, but not to $H^{1/2}$. By contrast, for $q=4$ and $0<\alpha<6$ the equilibrium does have an $L^2$ density.

\subsection*{Main ingredients of the proofs}

Global regularization by contraction and convolution, used for the fourth-power energy in \cite[Section 4]{White2024}, yields the upper bound for the energy tail. Localization of the energy allows us to retain the same tail bound for localized submeasures near the endpoints. With this control in place, we use two complementary variations.

First, we dilate the interval, reducing the energy by the factor $(1+h)^{-1-\alpha}$, and move the mass near the endpoints back into the original interval. Minimality forces the cost of moving this mass back to compensate for the energy saving of order $h$. This balance determines the lower bound in \eqref{eq:intro-masa}. Combined with the upper tail bound through a test function of integral zero, the lower mass bound forces $|F|$ to be bounded below by a constant times $R^{-\beta}$ on subsets of annuli of fixed ratio, with relative measure uniformly bounded below. This gives a lower bound for the tail and rules out faster decay.

Second, we diffuse a submeasure defined by a nonnegative trigonometric multiplier and a cutoff ensuring that the variation preserves positivity and support. Weighted monotonicity of the gradient of the energy gives, for integers $n\ge1$, with $\Delta_nF=F(\cdot+n)-F$ and $S_n=|F(\cdot+n)|+|F|$,
\begin{equation}\label{eq:intro-coercividad}
 \int_{\mathbb R}|\xi|^{2+\alpha}S_n^{q-2}|\Delta_nF|^2\,\mathrm{d}\xi\le C_{q,\alpha}n^{2+\alpha},
\end{equation}
where the integrand is set to zero when $S_n=0$ (Theorem~\ref{thm:coercividad-q}). A weighted average of translates of $F$, formed before taking absolute values, gives a high-frequency coercivity bound of linear order in the averaging scale. Combined with cancellation at low frequencies when $\beta>1$, this yields uniform estimates under rescaling (Theorem~\ref{thm:reescalamiento-q}). This step controls concentration within spatial annuli and allows us to determine the integrability of the density. Summing the localized pieces gives global Fourier decay; for $1<q<2$, we iterate the estimate derived from mixed coercivity. The decay threshold obtained in this way coincides with the one imposed by the endpoint mass bound.

Section~\ref{sec:fundamentos} establishes the dual framework and the homogeneous model. Section~\ref{sec:exponentes} develops the tail estimate, localization and coercivity. Sections~\ref{sec:frontera} and \ref{sec:escala-frontera} treat mass concentration, two-sided Fourier estimates, rescaling and integrability. Section~\ref{sec:espectro} completes the global characterization and its Sobolev consequences.

\paragraph{Functional notation.}
We denote the Lebesgue measure of a measurable set by $|E|$ and the $L^r$ norm, $1\le r\le\infty$, with respect to Lebesgue measure by $\|\cdot\|_r$, on the indicated domain or on the entire ambient space if no domain is specified. We write $A\lesssim B$ if $A\le CB$, $A\gtrsim B$ if $A\ge cB$, and $A\asymp B$ if both inequalities hold, with positive constants independent of the scale; subscripts indicate their dependence. For $0<r<\infty$, the weak Lebesgue space (a Lorentz space) $L^{r,\infty}(\Omega)$ is characterized by finiteness of the quasi-norm
\[
 \sup_{\lambda>0}\lambda\,|\{x\in\Omega:|g(x)|>\lambda\}|^{1/r};
\]
see \cite[Section 1.4]{Grafakos2014}. We use the same quasi-norm when $r\le1$. We write $\mathcal S$ for the Schwartz space and $\mathcal S'$ for its dual, the space of tempered distributions. With our Fourier normalization, $H^s(\mathbb R^d)$ is the space of $u\in\mathcal S'(\mathbb R^d)$ whose Fourier transform is represented by a function and satisfies
\[
 \|u\|_{H^s}^2=\int_{\mathbb R^d}(1+|\xi|^2)^s|\widehat u(\xi)|^2\,\mathrm{d}\xi<\infty.
\]
For an open set $\Omega$, the notation $u\in H^s_{\mathrm{loc}}(\Omega)$ means that $\phi u$, extended by zero, belongs to $H^s(\mathbb R^d)$ for every $\phi\in C_c^\infty(\Omega)$. For $0<\gamma\le1$, $C^{0,\gamma}$ denotes the space of bounded continuous functions satisfying $\sup_{x\ne y}|g(x)-g(y)|/|x-y|^\gamma<\infty$; the subscript $\mathrm{loc}$ indicates that these bounds hold on every compact subset of the interior. These conventions distinguish interior regularity from regularity up to the boundary.

For $s\ge0$ and a finite measure $\nu$, we also use the homogeneous seminorm
\[
 \|\nu\|_{\dot H^s}^2=\int_{\mathbb R}|\xi|^{2s}|\widehat\nu(\xi)|^2\,\mathrm{d}\xi,
\]
with value $+\infty$ if the integral diverges and with weight identically one if $s=0$. The same convention applies to functions whose Fourier transform is represented by a function.

\section{Fourier capacities and equilibrium measures}
\label{sec:fundamentos}

Our Fourier transform convention is
\[
\widehat\mu(\xi)=\int_{\mathbb{R}^d}e^{-2\pi i x\cdot\xi}\,\mathrm{d}\mu(x).
\]
The same convention applies to functions and tempered distributions; we write $\mathcal F^{-1}$ for the inverse Fourier transform, with the opposite sign in the exponent. In particular, the Fourier transform is unitary on $L^2$. We use the standard Fourier inversion and convolution formulas, Plancherel's theorem and Young's inequality; see \cite[Chapters 1 and 2]{Grafakos2014}. For a positive measure $\nu$, the space $L^r(\nu)$ is defined with respect to $\nu$; in particular, for a weight $w$ that is positive almost everywhere,
\[
 \|G\|_{L^r(w\,\mathrm{d}\xi)}=\left(\int w|G|^r\,\mathrm{d}\xi\right)^{1/r},\qquad 1\le r<\infty.
\] We denote by $\mathcal P(K)$ the positive probability measures (Borel Radon measures) supported on a nonempty compact set $K\subset\mathbb{R}^d$. For a Borel map $T$, $T_\#\mu$ denotes the pushforward measure, defined by $(T_\#\mu)(E)=\mu(T^{-1}(E))$. If $\phi$ is a bounded Borel multiplier, we set $\mathrm{d}(\phi\mu)=\phi\,\mathrm{d}\mu$. Constants denoted by $C$ may vary from line to line; their dependence is specified whenever they are not universal.

\begin{definition}\label{def:capacidad}
Let $1<p<\infty$, $q=p/(p-1)$, and let $k$ be a measurable, strictly positive, finite, even weight satisfying, for some constants $C_k,N_k$,
\[
k(\xi+\eta)\le C_k(1+|\xi|)^{N_k}k(\eta).
\]
Hörmander's spaces $B_{p,k}$ \cite[Chapter II, Section 2.2]{Hormander1963} consist of tempered distributions whose Fourier transforms are represented by functions satisfying
\[
 B_{p,k}=\{u\in\mathcal S'(\mathbb R^d):\ k\widehat u\in L^p\},\qquad \|u\|_{B_{p,k}}=\|k\widehat u\|_p.
\]
In particular, for $p=2$ and $k(\xi)=(1+|\xi|^2)^{s/2}$ we recover $H^s(\mathbb R^d)$ with the norm specified in the introduction. Following \cite{LeonVergara2026}, we define the capacity and the dual energy by
\[
 c_{p,k}(K)=\inf\{\|u\|_{B_{p,k}}:
 u\in C_c^\infty(\mathbb{R}^d;\mathbb{R}),\ u\ge1\text{ on }K\},
\qquad
 \mathcal E_{q,k}(\mu)=\int_{\mathbb{R}^d}k^{-q}|\widehat\mu|^q\,\mathrm{d}\xi.
\]
The capacity is normalized by the norm rather than its $p$-th power.
\end{definition}

\begin{theorem}[Capacitary duality]\label{thm:dualidad}
We have
\[
 c_{p,k}(K)=\left(\inf_{\mu\in\mathcal P(K)}\|k^{-1}\widehat\mu\|_q\right)^{-1},
\]
with the convention $1/\infty=0$. If $c_{p,k}(K)>0$, there is a unique probability measure $\mu_K$ minimizing $\mathcal E_{q,k}$.
\end{theorem}
\begin{proof}
The temperate weight condition gives polynomial bounds on $k$ and $k^{-1}$ (take $\eta=0$ and $\xi=-\eta$, respectively). For every admissible test function and every probability measure of finite energy, Fourier inversion and Hölder's inequality give
\[
 1\le\int u\,\mathrm{d}\mu\le\|k\widehat u\|_p\|k^{-1}\widehat\mu\|_q.
\]
Taking the infimum over admissible test functions yields $c_{p,k}(K)\ge\|k^{-1}\widehat\mu\|_q^{-1}$. Taking the supremum of these lower bounds over probability measures of finite energy gives the reciprocal of the infimum of the norms. If the capacity is zero, the same inequality rules out any probability measure of finite energy, so both sides of the formula vanish.

Suppose that $c=c_{p,k}(K)>0$ (finiteness follows from the existence of admissible test functions). In $C(K;\mathbb{R})$, the convex sets
\[
 A=\{u|_K:u\in C_c^\infty(\mathbb{R}^d;\mathbb{R}),\ \|k\widehat u\|_p<c\},
 \qquad B=\{v:v>1\text{ on }K\}
\]
are disjoint, and $B$ is open. By the convex separation theorem \cite[Chapter 5]{Folland1999}, there exists a nonzero continuous linear functional $\Lambda$ such that $\sup_A\Lambda\le\inf_B\Lambda$. If $v\ge0$, then $2+tv\in B$ for every $t\ge0$; hence $\Lambda(v)\ge0$. The Riesz--Markov representation theorem \cite[Chapter 7]{Folland1999} and normalization allow us to write $\Lambda(v)=\int v\,\mathrm{d}\mu$ with $\mu\in\mathcal P(K)$. We now have $\inf_B\Lambda=1$. The symmetry of $A$ and homogeneity give, for every real-valued test function,
\[
 |\textstyle\int u\,\mathrm{d}\mu|\le c^{-1}\|k\widehat u\|_p.
\]
The same bound holds for complex-valued test functions: we choose a phase factor $e^{i\vartheta}$ such that $\int e^{i\vartheta}u\,\mathrm{d}\mu=|\int u\,\mathrm{d}\mu|$ and apply the bound for real-valued functions to $v=\operatorname{Re}(e^{i\vartheta}u)$. Indeed,
\[
 \widehat v(\xi)=\tfrac12\big(e^{i\vartheta}\widehat u(\xi)+e^{-i\vartheta}\overline{\widehat u(-\xi)}\big).
\]
Since $k$ is even, the triangle inequality gives $\|k\widehat v\|_p\le\|k\widehat u\|_p$.

By the Hahn--Banach theorem \cite[Chapter 5]{Folland1999}, the complex linear functional $k\widehat u\mapsto\int u\,\mathrm{d}\mu$ extends to $L^p$ with norm at most $1/c$. Representing it by $G\in L^q$ via $L^p$ duality \cite[Chapter 6]{Folland1999}, with the bilinear pairing, we obtain $\|G\|_q\le1/c$ and
\[
 \int k\widehat u G\,\mathrm{d}\xi=\int u\,\mathrm{d}\mu
 =\int\widehat u(\xi)\widehat\mu(-\xi)\,\mathrm{d}\xi.
\]
By the polynomial bounds on $k$, the difference $kG-\widehat\mu(-\cdot)$ defines a tempered distribution vanishing on $\mathcal F(C_c^\infty)$, which is dense in $\mathcal S$ since $C_c^\infty$ is dense there and Fourier transformation is an automorphism of $\mathcal S$. Thus $kG=\widehat\mu(-\cdot)$ in the sense of distributions and hence almost everywhere. Since the weight is even, $\|k^{-1}\widehat\mu\|_q\le1/c$. This proves the equality and yields a minimizer. Strict convexity of $L^q$ and injectivity of the Fourier transform give uniqueness.
\end{proof}

\begin{proposition}[Potential and first variation]\label{prop:potencial}
For a finite positive measure $\mu$ of finite energy, the distributional potential
\[
 U_{p,k}^{\mu}=\mathcal F^{-1}\big(k^{-q}|\widehat\mu|^{q-2}\widehat\mu\big)
\]
belongs to $B_{p,k}$ (the multiplier is set to zero when $\widehat\mu=0$). It satisfies
\[
 \|k\widehat U_{p,k}^{\mu}\|_p^p=\mathcal E_{q,k}(\mu),
 \qquad \langle U_{p,k}^{\mu},\mu\rangle=\mathcal E_{q,k}(\mu),
\]
where the pairing is defined in the frequency domain. If $\mu=\mu_K$ and $\nu\in\mathcal P(K)$ has finite energy, then
\begin{equation}\label{eq:variacion-general}
 \operatorname{Re}\int k^{-q}|\widehat\mu|^{q-2}\overline{\widehat\mu}
 (\widehat\nu-\widehat\mu)\,\mathrm{d}\xi\ge0.
\end{equation}
\end{proposition}
\begin{proof}
Indeed, $k\widehat U_{p,k}^{\mu}=|k^{-1}\widehat\mu|^{q-2}k^{-1}\widehat\mu$, so $(q-1)p=q$ gives the first identity. The second follows by pairing the multiplier with $\overline{\widehat\mu}$; the integral is absolutely convergent and equals $\mathcal E_{q,k}(\mu)$. The multiplier defines a tempered distribution by the polynomial bounds on the weight. The derivative at $t=0$ of $\mathcal E_{q,k}((1-t)\mu+t\nu)$ is $q$ times the left-hand side of \eqref{eq:variacion-general}; differentiation is justified by the differentiability of the $q$-th power of the norm on $L^q$, or by domination by $C(|k^{-1}\widehat\mu|+|k^{-1}\widehat\nu|)^q$. The right derivative is nonnegative by minimality.
\end{proof}

If the capacity is positive, we define the capacitary measure $\lambda_K=c_{p,k}(K)^p\mu_K$. Its mass and energy both equal $c_{p,k}(K)^p$, and its potential is $\mathcal E_{q,k}(\mu_K)^{-1}U_{p,k}^{\mu_K}$, by homogeneity. This normalization does not imply the existence of a primal minimizer.

\begin{proposition}\label{prop:pares}
If $k=1$ and $q=2m$, with $m\ge1$ an integer, then
\[
 \mathcal E_{2m,1}(\mu)=\|\mu^{*m}\|_2^2,
 \qquad U_{p,1}^\mu=\mu^{*m}*\widetilde\mu^{*(m-1)},
\]
where $\widetilde\mu(A)=\mu(-A)$, $\mu^{*m}$ denotes the convolution of $m$ copies of $\mu$, and $\mu^{*0}=\delta_0$ (the Dirac mass at zero). The first norm is infinite if the convolution has no density in $L^2$.
\end{proposition}
\begin{proof}
The identities follow from Plancherel's theorem and the convolution formula.
\end{proof}

\subsection{The interval model and autoconvolution}\label{sec:modelo}
From now on, $I=[0,1]$ and $d=1$. The quantitative variational estimates in the following sections are established for the parameter pairs
\[
 \mathcal A=\{(q,0):q>1\}\cup\{(q,\alpha):q>2,\ 0<\alpha<2q-2\}.
\]
For $q>1$ and $\alpha\ge0$ we set $w(\xi)=|\xi|^\alpha$ if $\alpha>0$ and $w=1$ if $\alpha=0$, and define
\begin{equation}\label{eq:modelo}
 M_{q,\alpha}=\min_{\mu\in\mathcal P(I)}\mathcal E_{q,\alpha}(\mu),\qquad
 \mathcal E_{q,\alpha}(\mu)=\int_{\mathbb R}w(\xi)|\widehat\mu(\xi)|^q\,\mathrm{d}\xi.
\end{equation}
The homogeneous weight is introduced directly in the energy; we do not assume that the inverse weight $w^{-1/q}$ satisfies the hypotheses of the preceding capacitary framework at the origin. We denote the minimizer by $\mu=\mu_{q,\alpha}$, write $F=\widehat\mu$ and $M=M_{q,\alpha}$, denote its density by $f=f_{q,\alpha}$ whenever it exists, and set $J_q(z)=|z|^{q-2}z$, with $J_q(0)=0$. In the case $\alpha=0$ we retain the abbreviations $\mu_q,F_q,M_q,\mathcal E_q,U_q$ and, whenever the density exists, $f_q$. We set
\[
 \beta=\frac{2+\alpha}{q}.
\]
Throughout the article, generic constants may depend on $q,\alpha$ and on the fixed test functions, but not on the scales or the translation indices. Two-sided estimates are understood with the same dependence.

\begin{proposition}[Equilibrium on the interval]\label{prop:equilibrio-homogeneo}
For every $q>1$ and $\alpha\ge0$, there is a unique minimizer, symmetric about $1/2$, and $0<M<\infty$. For every $\nu\in\mathcal P(I)$ of finite energy we have
\begin{equation}\label{eq:variacion-homogenea}
 \operatorname{Re}\int_{\mathbb R}w\overline{J_q(F)}(\widehat\nu-F)\,\mathrm{d}\xi\ge0.
\end{equation}
\end{proposition}
\begin{proof}
A smooth probability density compactly supported in the interior has finite energy by the rapid decay of its Fourier transform. Weak compactness of $\mathcal P(I)$ gives a convergent subsequence of any minimizing sequence; the Fourier transforms converge pointwise, and Fatou's lemma gives lower semicontinuity of the energy. Strict convexity of $L^q(w\,\mathrm{d}\xi)$, with $w>0$ almost everywhere, and injectivity of the Fourier transform ensure uniqueness. The strict positivity of $M$ follows from $|F(\xi)-1|\le2\pi|\xi|$, which holds for every probability measure on $I$. Reflection preserves the energy and the admissible class, so uniqueness implies symmetry. Finally, differentiating the energy of $(1-t)\mu+t\nu$ at $t=0^+$ in the space $L^q(w\,\mathrm{d}\xi)$ gives \eqref{eq:variacion-homogenea}.
\end{proof}

For $\alpha=0$, Theorem~\ref{thm:dualidad} gives $c_{q/(q-1),1}(I)=M_q^{-1/q}$. The distributional potential of the homogeneous model is $U=\mathcal F^{-1}(wJ_q(F))$. For $q=2m$, with $m\ge1$ an integer, the energy is the squared homogeneous seminorm $\|\cdot\|_{\dot H^{\alpha/2}}$ of the convolution $\mu^{*m}$:
\[
 \mathcal E_{2m,\alpha}(\mu)=\int_{\mathbb R}|\xi|^\alpha|\widehat{\mu^{*m}}(\xi)|^2\,\mathrm{d}\xi.
\]
This identity does not remove the restriction that the argument of the seminorm be a convolution power of a probability measure.

\begin{proposition}[Equilibrium on the critical line]\label{prop:uniforme-critica}
For every $q\ge2$ and $\alpha=q-2$, the unique equilibrium measure is the uniform probability measure on $I$. Its energy is
\[
 M_{q,q-2}=\pi^{2-q}\int_0^1 |\sin(\pi t)|^{q-2}\,\mathrm{d}t,
\]
where the integrand is identically one if $q=2$. In particular, $M_{4,2}=1/(2\pi^2)$.
\end{proposition}
\begin{proof}
The case $q=2$ follows from Plancherel's theorem and the Cauchy--Schwarz inequality. Suppose that $q>2$. Every probability measure $\nu$ of finite energy on this line has a density in $L^2$: its Fourier transform is bounded near the origin and, by Hölder's inequality,
\[
 \int_{|\xi|\ge1}|\widehat\nu|^2\,\mathrm{d}\xi
 \le \mathcal E_{q,q-2}(\nu)^{2/q}
 \left(\int_{|\xi|\ge1}|\xi|^{-2}\,\mathrm{d}\xi\right)^{1-2/q}.
\]
Plancherel's theorem in the distributional sense gives the assertion. By translation, we work on $I_0=[-1/2,1/2]$. We write $u=\mathbf1_{I_0}$ and $S=\widehat u=\sin(\pi\xi)/(\pi\xi)$, with $S(0)=1$. The energy of $u$ is finite, since the integrand decays as $O(|\xi|^{-2})$ at infinity. The first variation multiplier admits the factorization
\[
 |\xi|^{q-2}J_q(S(\xi))=P_q(\xi)S(\xi),\qquad
 P_q(\xi)=\pi^{2-q}|\sin(\pi\xi)|^{q-2}.
\]
The function $P_q$ is continuous and one-periodic. The Fejér sums $P_{q,N}=\sum_{|j|\le N}c_{j,N}e^{2\pi ij\xi}$ converge uniformly to $P_q$ (see \cite{Grafakos2014}) and preserve the zeroth Fourier coefficient $c_0=\int_0^1P_q(t)\,\mathrm{d}t$. By Plancherel's theorem,
\[
 \mathcal F^{-1}(P_{q,N}S)=\sum_{|j|\le N}c_{j,N}u(\cdot+j)
 \longrightarrow U:=\mathcal F^{-1}(P_qS)\quad\text{in }L^2(\mathbb R).
\]
In the interior of $I_0$, only the term $j=0$ contributes, so $U=c_0$ almost everywhere on $I_0$. For any probability measure of finite energy with density $v$ on $I_0$, Plancherel's identity gives
\[
 \operatorname{Re}\int |\xi|^{q-2}\overline{J_q(S)}(\widehat v-S)\,\mathrm{d}\xi
 =\int_{I_0} U(v-u)\,\mathrm{d}x=0.
\]
The equality does not require evaluating the potential at the endpoints. Convexity of $|z|^q$ shows that $u$ is a minimizer, and strict convexity and injectivity of the Fourier transform ensure uniqueness. Finally, $\mathcal E_{q,q-2}(u\,\mathrm{d}x)=\int_{I_0}Uu\,\mathrm{d}x=c_0$, which gives the stated value. We translate back to $I$.
\end{proof}

For $(q,\alpha)=(4,0)$, Proposition~\ref{prop:pares} identifies the energy with $\|\mu*\mu\|_2^2$. By the Cauchy--Schwarz inequality on $[0,2]$, we have $M_4\ge1/2$, and the uniform density, whose autoconvolution is triangular, gives $M_4\le2/3$. Passing from densities to probability measures does not change the infimum, as the following lemma shows.

\begin{lemma}\label{lem:relajacion}
The minimum $M_4$ equals the infimum of $\|f*f\|_2^2$ over probability densities supported on $I$, both in $L^1$ and in $C_c^\infty((0,1))$.
\end{lemma}
\begin{proof}
The densities are admissible for the problem over measures. Conversely, given a probability measure $\mu$ of finite energy, we contract it by the map $x\mapsto\varepsilon+(1-2\varepsilon)x$ and convolve the resulting measure with a nonnegative smooth kernel of mass one supported in the interval centered at zero of radius $\varepsilon/2$, for $0<\varepsilon<1/4$. The resulting density $f_\varepsilon$ belongs to $C_c^\infty((0,1))$ and has integral one. If $\rho_\varepsilon$ denotes the smoothing kernel, its Fourier transform satisfies
\[
 \widehat f_\varepsilon(\xi)=e^{-2\pi i\varepsilon\xi}\widehat\mu((1-2\varepsilon)\xi)\widehat\rho_\varepsilon(\xi),\qquad |\widehat\rho_\varepsilon|\le1.
\]
Integrating the fourth power and changing variables to $(1-2\varepsilon)\xi$ gives $\mathcal E_4(f_\varepsilon\,\mathrm{d}x)\le(1-2\varepsilon)^{-1}\mathcal E_4(\mu)$. We apply this to $\mu_4$ and let $\varepsilon\downarrow0$.
\end{proof}

\section{Energy tails, localization and interior regularity}\label{sec:exponentes}

Global regularization provides the tail bound used below for localization, coercivity and the lower mass estimate.

\begin{proposition}[Global tail bound]\label{prop:cola-q}
For $(q,\alpha)\in\mathcal A$ and $R\ge1$,
\begin{equation}\label{eq:cola-q}
 \int_{|\xi|\ge R}w|F|^q\,\mathrm{d}\xi\le C_{q,\alpha} M R^{-1}.
\end{equation}
In particular, $F\in L^q(\mathbb R)$ and $|\{|F|>t\}|\le C_{q,\alpha}t^{-1/\beta}$ for $t>0$ (that is, $F\in L^{1/\beta,\infty}$ in the sense of the Lorentz quasi-norm, including the case $1/\beta\le1$).
\end{proposition}
\begin{proof}
Let $0<\varepsilon<1$. We contract the measure by the map $x\mapsto(1-\varepsilon)x$ and convolve it with the uniform probability measure on $[0,\varepsilon]$, obtaining a probability measure $\lambda_\varepsilon$ supported on $I$. This construction generalizes the regularization with an affine adjustment of the support in \cite[Section 4]{White2024}. The Fourier transform of the convolution and a change of variables give
\[
 \mathcal E_{q,\alpha}(\lambda_\varepsilon)=(1-\varepsilon)^{-1-\alpha}\int w|F|^q |s_0(\varepsilon\xi/(1-\varepsilon))|^q\,\mathrm{d}\xi,
\]
where $s_0(t)=\sin(\pi t)/(\pi t)$, $s_0(0)=1$. By minimality,
\[
 \int w|F|^q[1-|s_0(\varepsilon\xi/(1-\varepsilon))|^q] \,\mathrm{d}\xi\le M[1-(1-\varepsilon)^{1+\alpha}].
\]
To estimate the tail at radius $R$, we choose $\varepsilon=(1+R)^{-1}$ and use $|s_0(t)|\le1/\pi$ if $|t|\ge1$. This gives \eqref{eq:cola-q}. Since $\alpha\ge0$, we have $\int_{|\xi|\ge R}|F|^q\le C R^{-1-\alpha}$; near the origin, $|F|\le1$. For $0<t\le1$, the measure of the level set is bounded by $2R+Ct^{-q}R^{-1-\alpha}$. Choosing $R=t^{-1/\beta}$ gives the conclusion; for $t>1$ the set is empty.
\end{proof}

\begin{corollary}[Upper mass bounds and the potential]\label{cor:cola-q}
If $\beta<1$, then
\begin{equation}\label{eq:masa-superior-q}
 \mu([x-h,x+h])\le C h^\beta\qquad(x\in\mathbb R,\ 0<h\le1),
\end{equation}
and $U=\mathcal F^{-1}(wJ_q(F))\in C^{0,1-\beta}(\mathbb R)$, with $U\ge M$ on $I$ and equality on $\operatorname{supp}\mu$. If $1<\beta<2$, then $\mu=f\,\mathrm{d}x$, with $f\in C^{0,\beta-1}(\mathbb R)$ and $f(0)=f(1)=0$. In particular, for $0<h\le1$, we have $\mu([0,h])\le Ch^\beta$ and the analogous bound at the other endpoint. If $\beta=1$, the minimizer is the uniform measure by Proposition~\ref{prop:uniforme-critica}. In all cases the measure is atomless.
\end{corollary}
\begin{proof}
By H\"older's inequality on an annulus of radius $R\ge1$ and \eqref{eq:cola-q},
\begin{equation}\label{eq:momentos-corona-homogenea}
 \int_{R\le|\xi|<2R}|F|\le C R^{1-\beta},\qquad
 \int_{R\le|\xi|<2R}w|F|^{q-1}\le C R^{\beta-1}.
\end{equation}
For the second inequality we use $\int_{R\le|\xi|<2R}w\le C R^{1+\alpha}$ together with the weighted tail bound. If $\beta<1$, summing the first inequality over dyadic annuli yields $\int_{|\xi|\le R}|F|\le C R^{1-\beta}$. Let $\phi\in C_c^\infty(\mathbb R)$ be nonnegative and at least one on $[-1,1]$. By positivity and Fourier inversion,
\[
 \mu([x-h,x+h])\le h\int |\widehat\phi(h\xi)|\,|F(\xi)|\,\mathrm{d}\xi.
\]
For $|\xi|\le h^{-1}$, the preceding integral bound gives $Ch^\beta$. On the annuli $2^jh^{-1}\le|\xi|<2^{j+1}h^{-1}$, the rapid decay of $\widehat\phi$ bounds the contribution of each annulus by a constant times $h^\beta 2^{j(1-\beta-L)}$; the sum converges for $L\ge2$. This proves \eqref{eq:masa-superior-q}.

The second inequality in \eqref{eq:momentos-corona-homogenea} implies $wJ_q(F)\in L^1$ if $\beta<1$. For $0<|t|\le1$, Fourier inversion and $|e^{2\pi it\xi}-1|\le C\min(1,|t\xi|)$ give
\[
 |U(x+t)-U(x)|\le C\left(|t|+|t|\sum_{1\le R\le |t|^{-1}}R^\beta+\sum_{R>|t|^{-1}}R^{\beta-1}\right)\le C|t|^{1-\beta},
\]
where the sums are over dyadic radii. By Fubini's theorem, \eqref{eq:variacion-homogenea} is equivalent to $\int U\,\mathrm{d}(\nu-\mu)\ge0$ for probability measures of finite energy. Fourier inversion gives $\int U\,\mathrm{d}\mu=M$. Testing against probability measures with localized smooth densities and using continuity, we obtain $U\ge M$ on $I$, with equality on the support by the integral identity.

If $1<\beta<2$, the first inequality in \eqref{eq:momentos-corona-homogenea} gives $F\in L^1$. By Fourier inversion, $\mu=f\,\mathrm{d}x$ with $f$ continuous and bounded. For $0<|t|\le1$, the same splitting into low and high frequencies gives
\[
 |f(x+t)-f(x)|\le C\left(|t|+|t|\sum_{1\le R\le |t|^{-1}}R^{2-\beta}+\sum_{R>|t|^{-1}}R^{1-\beta}\right)\le C|t|^{\beta-1},
\]
where again the sums are over dyadic radii. Both series are bounded by a constant times their terms at scales comparable to $|t|^{-1}$ since $1<\beta<2$. As the continuous density is supported in $I$, it vanishes at both endpoints; in particular, $0\le f(x)\le C\operatorname{dist}(x,\partial I)^{\beta-1}$ for $x\in I$. Integration gives the upper mass bound. If $\beta=1$, necessarily $q\ge2$ and $\alpha=q-2$, so Proposition~\ref{prop:uniforme-critica} identifies the minimizer. In each case the measure has no atoms.
\end{proof}

\begin{lemma}[Energy localization]\label{lem:localizacion-q}
Let $\nu$ be a finite positive measure, $G=\widehat\nu$, with mass bounded by $C_0$ and $\int_{|\xi|\ge R}w|G|^q\,\mathrm{d}\xi\le C_0/R$ for $R\ge1$. Let $\chi\in C_c^\infty(\mathbb R)$ be nonnegative, $0<h\le1$, $\sigma_h=\chi((\cdot-b)/h)\nu$ and $a_h=\sigma_h(\mathbb R)$. Then
\begin{equation}\label{eq:localizacion-q}
 \int_{|\xi|\ge R}w|\widehat{\sigma_h}|^q\,\mathrm{d}\xi\le C/R\quad(R\ge h^{-1}),\qquad
 \mathcal E_{q,\alpha}(\sigma_h)\le C a_h^{1/\beta}
\end{equation}
in either of the following cases:
\begin{enumerate}[label=\textup{(\roman*)}]
 \item $\beta<1$, with no additional assumptions;
 \item $1<\beta<2$, if $\nu=g\,\mathrm{d}x$ with $g$ continuous, $g(b)=0$ and $a_h\le C_0h^\beta$.
\end{enumerate}
The constants are uniform in $b,h$ and over families of cutoffs with fixed compact support and uniformly bounded seminorms; they also depend on $q,\alpha,C_0$.
\end{lemma}
\begin{proof}
For (i), the proofs of Proposition~\ref{prop:cola-q} and Corollary~\ref{cor:cola-q}, using the assumed tail bound for $G$, give $\int_{|\xi|\ge R}|G|^q\le C R^{-1-\alpha}$, $\int_{|\xi|\le R}|G|\le C R^{1-\beta}$ and $a_h\le Ch^\beta$. By Fourier inversion and Fubini's theorem, $\widehat{\sigma_h}=K_{h,b}*G$, with $K_{h,b}(\xi)=he^{-2\pi ib\xi}\widehat\chi(h\xi)$. We have $\|K_{h,b}\|_1\le C$ and $\||\cdot|^{\alpha/q}K_{h,b}\|_1\le Ch^{-\alpha/q}$ (with weight one if $\alpha=0$).

Fix $R\ge h^{-1}$ and set $G_{\rm hi}=G\mathbf1_{\{|\xi|>R/2\}}$ and $G_{\rm lo}=G-G_{\rm hi}$. By $|\xi|^{\alpha/q}\le C(|\xi-\eta|^{\alpha/q}+|\eta|^{\alpha/q})$ and Young's inequality,
\[
 \|w^{1/q}(K_{h,b}*G_{\rm hi})\|_q\le C(R^{-1/q}+h^{-\alpha/q}R^{-(1+\alpha)/q})\le CR^{-1/q}.
\]
When $R/2<1$, the bounds remain valid upon increasing the constant, since $G$ is bounded near zero. The last inequality uses $hR\ge1$. For $|\xi|\ge R$ and $|\eta|\le R/2$, the kernel is bounded in modulus by $C_Lh(1+h|\xi|)^{-L}$. Thus
\[
 |K_{h,b}*G_{\rm lo}(\xi)|\le C_LhR^{1-\beta}(h|\xi|)^{-L}.
\]
Raising this bound to the power $q$ and integrating with weight $w$ over $|\xi|\ge R$, we obtain, if $Lq>1+\alpha$,
\[
 \int_{|\xi|\ge R}w|K_{h,b}*G_{\rm lo}|^q\le C_L R^{-1}(hR)^{q(1-L)},
\]
since $q\beta=2+\alpha$. For sufficiently large $L\ge2$, the two contributions give the first bound in \eqref{eq:localizacion-q}. If $a_h>0$, positivity gives $|\widehat{\sigma_h}|\le a_h$. The low-frequency contribution is thus bounded by $C R^{1+\alpha}a_h^q$, and the high-frequency contribution by $C/R$. These bounds balance at $R=a_h^{-1/\beta}$; to remain within the range of validity of the tail estimate, we choose $R=\max(h^{-1},a_h^{-1/\beta})$. The upper mass bound implies $R\le C a_h^{-1/\beta}$. Hence
\[
 \mathcal E_{q,\alpha}(\sigma_h)\le C(R^{1+\alpha}a_h^q+R^{-1})\le C a_h^{1/\beta},
\]
since $q-(1+\alpha)/\beta=1/\beta$. If $a_h=0$, the assertion is immediate.

For (ii), we translate so that $b$ is the origin (the moduli of the Fourier transforms and the bounds are unchanged). Applying weighted Hölder's inequality on each annulus, as in \eqref{eq:momentos-corona-homogenea}, and summing over dyadic annuli gives
\begin{equation}\label{eq:cola-momentos-q}
 \int_{|\eta|>R}|G(\eta)|\,\mathrm{d}\eta\le C R^{1-\beta},\qquad
 \int_{|\eta|\le R}|\eta||G(\eta)|\,\mathrm{d}\eta\le C R^{2-\beta},\quad R\ge1.
\end{equation}
Since $G\in L^1$ and $g(0)=0$, Fourier inversion gives $\int G=0$. Let $K_h(\xi)=h\widehat\chi(h\xi)$. Thus $\widehat{\sigma_h}=K_h*G=\int [K_h(\cdot-\eta)-K_h]G(\eta)\,\mathrm{d}\eta$. For $R\ge h^{-1}$, we decompose this expression into
\begin{align*}
 I_1(\xi)&=\int_{|\eta|\le R/2}[K_h(\xi-\eta)-K_h(\xi)]G(\eta)\,\mathrm{d}\eta,\\
 I_2(\xi)&=K_h*(G\mathbf1_{\{|\eta|>R/2\}})(\xi),\\
 I_3(\xi)&=-K_h(\xi)\int_{|\eta|>R/2}G(\eta)\,\mathrm{d}\eta.
\end{align*}
For $|\xi|\ge R$, $|\eta|\le R/2$, the fundamental theorem of calculus gives
\[
 |K_h(\xi-\eta)-K_h(\xi)|\le C_N h^2 |\eta|(1+h|\xi|)^{-N}.
\]
By \eqref{eq:cola-momentos-q}, the modulus of $I_1$ is at most $C_Lh^2R^{2-\beta}(h|\xi|)^{-L}$ on $|\xi|\ge R$. Integrating with weight $w$, for an integer $L\ge2$ such that $Lq>1+\alpha$, we obtain
\[
 \|w^{1/q}I_1\|_{L^q(|\xi|\ge R)}\le C_L h^2 R^{2-\beta+(1+\alpha)/q}(hR)^{-L}
 =C_L R^{-1/q}(hR)^{2-L}.
\]
For $I_2$ we apply the same weighted Young inequality as in (i). The unweighted tail is $O(R^{-1-\alpha})$; thus
\[
 \|w^{1/q}I_2\|_q\le C(R^{-1/q}+h^{-\alpha/q}R^{-(1+\alpha)/q})\le CR^{-1/q}.
\]
For $I_3$, we use the first bound in \eqref{eq:cola-momentos-q} with radius $R/2$. Thus $|I_3(\xi)|\le C_LhR^{1-\beta}(h|\xi|)^{-L}$, and hence
\[
 \|w^{1/q}I_3\|_{L^q(|\xi|\ge R)}\le C_Lh R^{1-\beta+(1+\alpha)/q}(hR)^{-L}
 = C_L R^{-1/q}(hR)^{1-L}.
\]
These estimates use $q\beta=2+\alpha$ and, when $R/2<1$, the boundedness of $G$ near the origin. Since $hR\ge1$, the first bound in \eqref{eq:localizacion-q} follows. The assumption $a_h\le C_0h^\beta$ allows us to choose $R=\max(h^{-1},a_h^{-1/\beta})\le C a_h^{-1/\beta}$ if $a_h>0$. Balancing the two regions as in (i) gives $\mathcal E_{q,\alpha}(\sigma_h)\le C a_h^{1/\beta}$. If $a_h=0$, the measure is zero.
\end{proof}

\subsection{Diffusion of submeasures and coercivity}

We apply diffusion to submeasures defined by trigonometric multipliers that vanish at the endpoints.

For a finite measure $\nu$ with Fourier transform $G\in L^q$ and $w^{1/q}G\in L^q$, and a smooth test function $\phi\in C_c^\infty(\mathbb R)$, Fourier inversion, Fubini's theorem and Young's inequality give
\begin{equation}\label{eq:mult-suave-q}
 \|\widehat{\phi\nu}\|_q\le\|\widehat\phi\|_1\|G\|_q,\qquad
 \|w^{1/q}\widehat{\phi\nu}\|_q\le C\big(\|\widehat\phi\|_1\|w^{1/q}G\|_q+\|w^{1/q}\widehat\phi\|_1\|G\|_q\big).
\end{equation}
The unweighted estimate suffices when $\alpha=0$; in this case $\|\widehat{\phi((\cdot-b)/h)}\|_1=\|\widehat\phi\|_1$. For an endpoint cutoff with $\alpha>0$, the second term in the weighted estimate could lose a power of the scale. Lemma~\ref{lem:localizacion-q} avoids this loss.

\begin{lemma}[Endpoint cutoff]\label{lem:corte-q}
Fix $\chi\in C_c^\infty((-2,2))$, $0\le\chi\le1$, equal to one on $[-1,1]$. If $\psi_n(x)=1-\cos(2\pi nx)$, $n\ge1$ an integer, and $b\in\{0,1\}$, then
\[
 \|\widehat{\psi_n\chi((\cdot-b)/h)}\|_1\le C n^2 h^2.
\]
\end{lemma}
\begin{proof}
Set $K_h(\xi)=h\widehat\chi(h\xi)$. Since $nb$ is an integer, the Fourier transform of the product is
\[
 e^{-2\pi ib\xi}\big[K_h(\xi)-\tfrac12 K_h(\xi+n)-\tfrac12 K_h(\xi-n)\big].
\]
Two applications of the fundamental theorem of calculus give
\[
 K_h(\xi+n)+K_h(\xi-n)-2K_h(\xi)
 =\int_{-n}^{n}(n-|t|)K_h''(\xi+t)\,\mathrm{d}t.
\]
The $L^1$ norm of this difference is at most $n^2\|K_h''\|_1=n^2 h^2\|\widehat\chi''\|_1$. The phase factor does not affect the norm, and the factor $1/2$ is absorbed into the constant.
\end{proof}

\begin{lemma}[Weighted monotonicity for $q>1$]\label{lem:monotonia-q}
There exist $c_q,C_q>0$ such that for $a,b\in\mathbb C$ and $A,B\ge0$,
\begin{multline}\label{eq:monotonia-q}
 \operatorname{Re}\big[(A J_q(a)-B J_q(b))\overline{(a-b)}\big]\\
 \ge c_q(A+B)(|a|+|b|)^{q-2}|a-b|^2
 -C_q|\sqrt A-\sqrt B|^2(|a|^q+|b|^q).
\end{multline}
The coercive term is defined to be zero if $a=b=0$.
\end{lemma}
\begin{proof}
In $\mathbb C\simeq\mathbb R^2$, the differential of $J_q$ at $z\ne0$ satisfies
\[
 D J_q(z)[v]\cdot v\ge\min(1,q-1)|z|^{q-2}|v|^2.
\]
Integrating along the segment joining $a,b$ yields
\[
 \operatorname{Re}[(J_q(a)-J_q(b))\overline{(a-b)}]\ge c_q S^{q-2}|a-b|^2,
 \qquad S=|a|+|b|.
\]
For $1<q<2$, we use the fact that the modulus along the segment does not exceed $S$; if the segment passes through zero, the singularity of order $q-2>-1$ is integrable. For $q\ge2$, we restrict the integration to the quarter of the segment adjacent to the endpoint of greater modulus, where the modulus is at least $S/4$. The cases $S=0$ or $A+B=0$ are immediate. We decompose
\[
 A J_q(a)-B J_q(b)=\tfrac{A+B}{2}(J_q(a)-J_q(b))
 +\tfrac{A-B}{2}(J_q(a)+J_q(b)).
\]
The contribution of the second term to the pairing is bounded in modulus by $C_q|A-B|S^{q-1}|a-b|$. To apply Young's inequality for products, write $|A-B|S^{q-1}|a-b|$ as the product
\[
 \big((A+B)^{1/2}S^{(q-2)/2}|a-b|\big)
 \big(|A-B|(A+B)^{-1/2}S^{q/2}\big).
\]
We absorb a fraction of the square of the first factor into the coercive term, leaving an error of at most $C_q(A-B)^2 S^q/(A+B)$. The conclusion follows from $(A-B)^2/(A+B)\le2|\sqrt A-\sqrt B|^2$ and $S^q\le2^{q-1}(|a|^q+|b|^q)$.
\end{proof}

\begin{theorem}[Localized coercivity]\label{thm:coercividad-q}
For $(q,\alpha)\in\mathcal A$ and every integer $n\ge1$, with $\Delta_nF=F(\cdot+n)-F$ and $S_n=|F(\cdot+n)|+|F|$, we have
\begin{equation}\label{eq:coercividad-q}
 \int_{\mathbb R}|\xi|^{2+\alpha}S_n^{q-2}|\Delta_n F|^2\,\mathrm{d}\xi\le C_{q,\alpha} n^{2+\alpha}.
\end{equation}
The integrand is defined to be zero where $S_n=0$. For $q\ge2$, it follows that
\begin{equation}\label{eq:coercividad-q-potencia}
 \int_{\mathbb R}|\xi|^{2+\alpha}|\Delta_n F|^q\,\mathrm{d}\xi\le C_{q,\alpha}n^{2+\alpha},
\end{equation}
and if $1<q\le2$ (necessarily $\alpha=0$), the same bound holds with exponent two. When $\alpha=0$, the constants in these estimates may be written as $C_q M_q$.
\end{theorem}
\begin{proof}
If $\beta=1$ and $q>2$, the uniform measure in Proposition~\ref{prop:uniforme-critica} has Fourier transform $F(\xi)=(1-e^{-2\pi i\xi})/(2\pi i\xi)$, with its value at zero given by continuity. For $|\xi|\ge2n$, the periodicity of the numerator implies $|\Delta_nF(\xi)|\le Cn|\xi|^{-2}$ and $S_n\le C|\xi|^{-1}$. Since $\alpha=q-2$, the coercive integral over this region is at most $Cn^2\int_{|\xi|\ge2n}|\xi|^{-2}\,\mathrm{d}\xi\le Cn$. For $|\xi|<2n$, we use $|\Delta_nF|\le S_n$, $|\xi|^{2+\alpha}\le (2n)^{2+\alpha}$ and $F\in L^q$ to obtain the bound $Cn^{2+\alpha}$. This proves the assertion on the critical line. In the remaining cases we proceed by diffusion.

We use $\psi_n=1-\cos(2\pi n\cdot)$, which vanishes quadratically at $0,1$ and thus prevents a first-order contribution from intervals adjacent to the endpoints, and the cutoff $\chi$ of Lemma~\ref{lem:corte-q}. For $0<h<1/4$, we define on $I$
\[
 \theta_h=1-\chi(\cdot/h)-\chi((\cdot-1)/h),\quad \sigma_h=\psi_n\theta_h\mu,\quad
 \rho_h=(2h)^{-1}\mathbf1_{[-h,h]}\,\mathrm{d}x.
\]
The two endpoint cutoffs have disjoint supports, $0\le\sigma_h\le2\mu$ and $\operatorname{supp}\sigma_h\subset[h,1-h]$. Thus $\mu+t(\rho_h*\sigma_h-\sigma_h)$ is a probability measure supported in $I$ for $0\le t\le1/2$. Its energy is finite by \eqref{eq:mult-suave-q} (extending the multipliers smoothly with compact support) and $|\widehat\rho_h|\le1$.

Let $\eta_h=\psi_n\mu-\sigma_h$. If $\alpha=0$, Lemma~\ref{lem:corte-q} gives $\|\widehat\eta_h\|_q\le Cn^2h^2 M_q^{1/q}$. If $\alpha>0$, for $nh\le1$ each error term is $n^2h^2$ times a localized submeasure with cutoff profile
\[
 \chi(t)\frac{1-\cos(2\pi nht)}{n^2h^2},\qquad t=(x-b)/h,\quad b=0,1.
\]
These profiles are nonnegative, have fixed support and have uniformly bounded derivatives by Taylor's formula with integral remainder applied to $1-\cos$. For $\beta<1$, their masses are $O(h^\beta)$ by \eqref{eq:masa-superior-q}, and Lemma~\ref{lem:localizacion-q}(i) gives energies $O(h)$. For $1<\beta<2$, the upper mass bound in Corollary~\ref{cor:cola-q} gives the same mass bound at the endpoints $b=0,1$, where in addition $f(b)=0$; we therefore apply part (ii) of the lemma at these centers. In both regimes the energies are $O(h)$. Consequently, $\|w^{1/q}\widehat\eta_h\|_q\le C n^2 h^{2+1/q}$.

The regularization is symmetric, so the corresponding dissipation is governed by a nonnegative real multiplier with a quadratic limit as the diffusion scale tends to zero. Set $W_h=1-\widehat\rho_h$, $A_h=wW_h$. We have $0\le W_h\le2$; applying \eqref{eq:variacion-homogenea} to the perturbation yields $\operatorname{Re}\int A_h\overline{J_q(F)}\widehat\sigma_h\le0$. H\"older's inequality and the error bounds give
\begin{equation}\label{eq:variacion-q-local}
 \operatorname{Re}\int A_h\overline{J_q(F)}\widehat{\psi_n\mu}\,\mathrm{d}\xi\le \begin{cases}
 C M_q n^2h^2,&\alpha=0,\\
 C n^2h^{2+1/q},&\alpha>0.
 \end{cases}
\end{equation}
In the first case, dominated convergence, $\|W_hJ_q(F)\|_{q/(q-1)}\to0$, improves the error to $o(h^2)$ for each fixed $n$. The Fourier transform of the product is $\widehat{\psi_n\mu}=F-(F(\cdot+n)+F(\cdot-n))/2$. Expanding the product of differences and shifting the integration variable, we see that the left-hand side of \eqref{eq:variacion-q-local} is
\[
 \frac12\int D_{n,h}(\xi)\,\mathrm{d}\xi,\qquad
 D_{n,h}=\operatorname{Re}\big[(A_h(\xi+n)\overline{J_q(F(\xi+n))}-A_h(\xi)\overline{J_q(F(\xi))})\Delta_nF\big].
\]
The integrals are finite by H\"older's inequality, since $F\in L^q$ and $w^{1/q}F\in L^q$ imply $F(\cdot\pm n)\in L^q(w\,\mathrm{d}\xi)$ for each fixed $n$.

The weighted monotonicity of Lemma~\ref{lem:monotonia-q} bounds this difference from below by a nonnegative term minus an error arising from the change in the weight between the two frequencies. To control this error, we use the square root of the diffusion multiplier. The identity
\[
 \sqrt{W_h(\xi)}=2^{-1/2}\|1-e^{-2\pi i(\cdot)\xi}\|_{L^2(\rho_h)}
\]
and the reverse triangle inequality imply that $\sqrt{W_h}$ is Lipschitz with constant $Ch$ and that $\sqrt{W_h(\xi)}\le Ch|\xi|$. For $\alpha>0$, when differentiating the product $|\xi|^{\alpha/2}\sqrt{W_h(\xi)}$, the latter factor compensates for the possible singularity of the derivative of the weight at zero. The product is locally absolutely continuous (including across zero), with derivative bounded in modulus by $Ch|\xi|^{\alpha/2}$ almost everywhere. Integrating along the segment joining $\xi$ and $\xi+n$, we obtain, also for $\alpha=0$,
\begin{equation}\label{eq:conmutador-homogeneo}
 |\sqrt{A_h(\xi+n)}-\sqrt{A_h(\xi)}|\le Chn(|\xi|+n)^{\alpha/2}.
\end{equation}
The integrated error in the monotonicity inequality is at most $Ch^2n^2\int (|\xi|+n)^\alpha S_n^q\,\mathrm{d}\xi\le Ch^2 n^{2+\alpha}$, using $n\ge1$ and the weighted and unweighted energies. If $\alpha=0$, this bound is $C_q M_q n^2h^2$. Retaining only $A_h(\xi)$ in the sum of the weights, we divide by $h^2$ and apply Fatou's lemma, with $W_h/h^2\to(2\pi^2/3)\xi^2$ and $n$ fixed. This proves \eqref{eq:coercividad-q}. For $q\ge2$, we use $|\Delta_nF|\le S_n$; for $q<2$, we use $S_n\le2$ where $\Delta_nF\ne0$.
\end{proof}

\begin{lemma}[Localized multiplication]\label{lem:multiplicacion-local-q}
Let $s\ge0$, $1\le r<\infty$ and $\phi\in C_c^\infty((0,1))$. If $(1+|\cdot|)^s\Delta_1F\in L^r$, then $(1+|\cdot|)^s\widehat{\phi\mu}\in L^r$. In particular, for $(q,\alpha)\in\mathcal A$ and $q\ge2$,
\begin{equation}\label{eq:multiplicacion-local-q}
 \int_{\mathbb R}(1+|\xi|)^{2+\alpha}|\widehat{\phi\mu}(\xi)|^q\,\mathrm{d}\xi<\infty.
\end{equation}
\end{lemma}
\begin{proof}
The quotient $m=\phi/(e^{-2\pi ix}-1)$ has a smooth extension by zero, and $\widehat{\phi\mu}=\widehat m*\Delta_1F$. By the inequality $1+|\xi|\le(1+|\xi-\eta|)(1+|\eta|)$ and Young's inequality,
\[
 \|(1+|\cdot|)^s\widehat{\phi\mu}\|_r\le
 \|(1+|\cdot|)^s\widehat m\|_1\,\|(1+|\cdot|)^s\Delta_1F\|_r.
\]
The first factor is finite by the rapid decay of $\widehat m$. For the stated special case, \eqref{eq:coercividad-q-potencia} and boundedness at low frequencies give $(1+|\cdot|)^\beta\Delta_1F\in L^q$; it suffices to take $s=\beta$ and $r=q$.
\end{proof}

\begin{corollary}[Absolute continuity and interior regularity]\label{cor:absoluta-q}
For $(q,\alpha)\in\mathcal A$ with $q<6+2\alpha$, we have $\mu=f\,\mathrm{d}x$. Moreover,
\[
 \begin{cases}
 f_q\in H^1_{\mathrm{loc}}((0,1)),&1<q\le2,\ \alpha=0,\\
 f\in H^s_{\mathrm{loc}}((0,1)),\quad 0\le s<(3+\alpha)/q-1/2,&q>2.
 \end{cases}
\]
\end{corollary}
\begin{proof}
If $q\le2$, Theorem~\ref{thm:coercividad-q} with $n=1$ gives $\Delta_1F\in L^2((1+\xi^2)\,\mathrm{d}\xi)$, since the low-frequency part is bounded. If $q>2$, H\"older's inequality and \eqref{eq:coercividad-q-potencia} on $R\le|\xi|<2R$, $R\ge1$, give
\[
 \int_{R\le|\xi|<2R}(1+\xi^2)^s|\Delta_1F|^2\,\mathrm{d}\xi\le C_{q,\alpha,s} R^{2s+1-2(3+\alpha)/q}.
\]
Summation over dyadic annuli gives a finite integral if $s<(3+\alpha)/q-1/2$. In both cases, Lemma~\ref{lem:multiplicacion-local-q} with $r=2$ and Plancherel's theorem give $\phi\mu\in H^s(\mathbb R)$ (with $s=1$ for $q\le2$) for every $\phi\in C_c^\infty((0,1))$. This implies the stated local regularity and absolute continuity on $(0,1)$. Corollary~\ref{cor:cola-q} excludes atoms at the endpoints.
\end{proof}

\begin{remark}
For $q>2$, the tail estimate alone gives $\int_{R\le|\xi|<2R}|F|^2\le C R^{1-2\beta}$ by H\"older's inequality. If $q<4+2\alpha$, it follows that $f\in H^s(\mathbb R)$ for $0\le s<\beta-1/2$. Coercivity yields an interior Sobolev gain of $1/q$ over this range and extends the sufficient range for absolute continuity to $q<6+2\alpha$; for $\beta>1$, a continuous density already follows from the tail estimate. Corollary~\ref{cor:interior-subcuadratico-q} improves the interior range for $1<q<2$, and Corollary~\ref{cor:sobolev-convoluciones-q} determines the global Sobolev regularity exactly.
\end{remark}

\section{Critical mass concentration at the endpoints}\label{sec:frontera}

\begin{theorem}[Mass concentration near the endpoints]\label{thm:frontera-q}
For every $(q,\alpha)\in\mathcal A$ there exist $c,C,h_0>0$ such that
\begin{equation}\label{eq:frontera-q}
 ch^\beta\le\mu([0,h])=\mu([1-h,1])\le Ch^\beta,\qquad 0<h<h_0.
\end{equation}
If $\beta<1$, the assertion does not require absolute continuity; the ratio $\mu([0,h])/h$ diverges. If $\beta=1$, this ratio equals one by Proposition~\ref{prop:uniforme-critica}. If $1<\beta<2$, the continuous density vanishes at the endpoints, the ratio $\mu([0,h])/h$ is comparable to $h^{\beta-1}$, and the global Hölder exponent is optimal: $f\in C^{0,\beta-1}(\mathbb R)$ but $f\notin C^{0,\gamma}(\mathbb R)$ for $\beta-1<\gamma\le1$.
\end{theorem}
\begin{proof}
The upper bound follows from Corollary~\ref{cor:cola-q}. If $\beta=1$, Proposition~\ref{prop:uniforme-critica} gives the exact mass $h$. We may therefore exclude the critical line for the remainder of the proof. For $0<h<1/4$, consider $T_h(x)=(1+h)(x-1/2)+1/2$ and $\nu_h=(T_h)_\#\mu$, supported on $[-h/2,1+h/2]$. If $V_h=\widehat{\nu_h}$, then $|V_h(\xi)|=|F((1+h)\xi)|$; in particular, the bounds in Proposition~\ref{prop:cola-q} are uniform in $h$ and $\mathcal E_{q,\alpha}(\nu_h)=M/(1+h)^{1+\alpha}$.

To control the energy of the translated submeasures, we introduce smooth cutoffs. Fix $\chi_0\in C_c^\infty((-1,1))$, $0\le\chi_0\le1$, equal to one on $[-1/2,1/2]$. Let
\[
 \sigma_h^-=\chi_0(\cdot/h)\nu_h,\qquad \sigma_h^+=\chi_0((\cdot-1)/h)\nu_h,
 \qquad a_h=\sigma_h^-(\mathbb R)+\sigma_h^+(\mathbb R).
\]
By the upper bounds in Corollary~\ref{cor:cola-q},
\[
 a_h\le \mu([0,2h])+\mu([1-2h,1])\le C h^\beta.
\]
For $\beta<1$, we apply Lemma~\ref{lem:localizacion-q}(i) to both submeasures. For $1<\beta<2$, the density of $\nu_h$ is continuous and vanishes at the endpoints of the dilated interval. We apply (ii) with $b=-h/2$ on the left and $b=1+h/2$ on the right, using the fixed profiles $\chi_0(\cdot-1/2)$ and $\chi_0(\cdot+1/2)$, respectively. In both cases $\mathcal E_{q,\alpha}(\sigma_h^\pm)\le C \sigma_h^\pm(\mathbb R)^{1/\beta}$.

If $\tau_t(x)=x+t$, define
\[
 \zeta_h=(\tau_h)_\#\sigma_h^- -\sigma_h^-+(\tau_{-h})_\#\sigma_h^+-\sigma_h^+,
 \qquad \lambda_h=\nu_h+\zeta_h.
\]
The cutoffs have disjoint supports and equal one on the portions of $[-h/2,1+h/2]$ outside $I$. Thus $\nu_h-\sigma_h^--\sigma_h^+$ is positive and supported on $I$. After translation, the left and right submeasures are supported on $[h/2,2h]$ and $[1-2h,1-h/2]$, respectively. Since translations preserve mass, $\lambda_h$ is a probability measure on $I$. Writing $B_h=\widehat\zeta_h$, we have
\[
 B_h=(e^{-2\pi i h\xi}-1)\widehat{\sigma_h^-}+(e^{2\pi i h\xi}-1)\widehat{\sigma_h^+}.
\]
The Fourier transform of each submeasure is bounded in modulus by its mass; moreover, the translation factors are bounded in modulus by $C\min(1,h|\xi|)$. The localization lemma and the triangle inequality in $L^q(w\,\mathrm{d}\xi)$ therefore imply
\[
 |B_h(\xi)|\le C a_h\min(1,h|\xi|),\qquad \int w|B_h|^q\le C a_h^{1/\beta}.
\]
In particular, $\lambda_h$ has finite energy. For every $q>1$ and $a,b\in\mathbb C$, integrating the differential of $z\mapsto |z|^q$ along the segment from $a$ to $a+b$ gives
\[
 \big||a+b|^q-|a|^q\big|\le C(|a|^{q-1}|b|+|b|^q).
\]
For the mixed term, the scale $h^{-1}$ separates the frequencies at which translation contributes the small factor $h|\xi|$ from those at which the tail bound is effective. The tail bound and Hölder's inequality on annuli give $\int_{R\le|\xi|<2R}w|V_h|^{q-1}\,\mathrm{d}\xi\le C R^{\beta-1}$ for $R\ge1$. Thus, summing over annuli up to $h^{-1}$ and using $|V_h|\le1$ at low frequencies,
\[
 \int_{|\xi|\le h^{-1}}w|V_h|^{q-1}|B_h|\,\mathrm{d}\xi
 \le C a_h h\int_{|\xi|\le h^{-1}}w|\xi||V_h|^{q-1}\,\mathrm{d}\xi
 \le C a_h h^{1-\beta}.
\]
At high frequencies we apply Hölder's inequality with respect to $w\,\mathrm{d}\xi$, with exponents $q/(q-1)$ and $q$. The tail bound for $w|V_h|^q$ of order $h$ and the estimate $\|w^{1/q}B_h\|_q\le C a_h^{1/(2+\alpha)}$ give
\[
 \int_{|\xi|>h^{-1}}w|V_h|^{q-1}|B_h|\,\mathrm{d}\xi
 \le C h^{1-1/q}a_h^{1/(2+\alpha)}.
\]
By minimality and scaling,
\[
 M[1-(1+h)^{-1-\alpha}]\le \mathcal E_{q,\alpha}(\lambda_h)-\mathcal E_{q,\alpha}(\nu_h)
 \le C\big(a_h h^{1-\beta}+h^{1-1/q}a_h^{1/(2+\alpha)}+a_h^{1/\beta}\big).
\]
Dividing by $h$ and writing $z_h=a_h/h^\beta$, we use $M[1-(1+h)^{-1-\alpha}]\ge c h$ to obtain $c\le C(z_h+z_h^{1/(2+\alpha)}+z_h^{1/\beta})$. The left-hand side remains bounded away from zero as $h$ decreases, whereas $z+z^{1/(2+\alpha)}+z^{1/\beta}\to0$ as $z\downarrow0$. Consequently, there exists $c>0$ such that $z_h\ge c$ uniformly for $0<h<1/4$. By symmetry of $\mu$ and the upper bound on $a_h$ in terms of the mass of the two intervals of length $2h$, we obtain $2\mu([0,2h])\ge a_h\ge ch^\beta$. Replacing $2h$ by $h$ and adjusting the constants gives \eqref{eq:frontera-q}.

If $1<\beta<2$, global Hölder regularity and vanishing at the endpoints were established in Corollary~\ref{cor:cola-q}. If $f$ belonged to $C^{0,\gamma}$ with $\gamma>\beta-1$, then $f(x)\le Cx^\gamma$ near zero and $\mu([0,h])\le Ch^{1+\gamma}=o(h^\beta)$, contradicting the lower bound. This proves optimality of the global Hölder exponent. The assertions concerning the ratio of mass to length follow by dividing \eqref{eq:frontera-q} by $h$.
\end{proof}

\subsection{Two-sided estimates in frequency}

The scale of mass concentration near the endpoints also imposes quantitative lower bounds on Fourier moments. The following proposition uses only the upper tail bound and the endpoint mass estimate.
\begin{proposition}[Lower bounds in frequency]\label{prop:saturacion-q}
For $(q,\alpha)\in\mathcal A$, there exist $0<a<1<A$, $R_0\ge1$ and $c,C>0$ such that, with $\Omega_R=\{\xi:aR\le|\xi|\le AR\}$, for $R\ge R_0$ we have

\begin{equation}\label{eq:corona-frecuencial}
 cR^{1-\beta}\le \int_{\Omega_R}|F(\xi)|\,\mathrm{d}\xi\le CR^{1-\beta}.
\end{equation}

More precisely, there exist $d,m>0$ such that

\begin{equation}\label{eq:nivel-frecuencial}
 |\{\xi\in\Omega_R:|F(\xi)|\ge dR^{-\beta}\}|\ge mR.
\end{equation}

The constants depend on $q,\alpha$ and the fixed test function used below, but not on $R$. Consequently:
\begin{enumerate}
\item $\displaystyle\int_{|\xi|\ge R}|\xi|^\alpha|F|^q\,\mathrm{d}\xi\asymp R^{-1}$ for sufficiently large $R$.
\item For $0<p<\infty$, $\int_{\Omega_R}|\xi|^{p\beta-1}|F|^p\,\mathrm{d}\xi\gtrsim_p1$, with a two-sided estimate if $p\le q$. In particular,
\begin{equation}\label{eq:momento-critico-q}
 \int_{1\le|\xi|\le T}|\xi|^{p\beta-1}|F|^p\,\mathrm{d}\xi\gtrsim_p\log T
\end{equation}
for sufficiently large $T$, with a two-sided estimate if $p\le q$. Proposition~\ref{prop:momentos-todos-q} will extend this last two-sided estimate to all $p>0$ throughout the admissible range.
\item $|\{\xi:|F(\xi)|>t\}|\asymp t^{-1/\beta}$ as $t\downarrow0$. In particular, $F\in L^{1/\beta,\infty}\setminus\bigcup_{0<r<\infty} L^{1/\beta,r}$, with the usual quasi-norm interpretation if $1/\beta<1$.
\item $\limsup_{|\xi|\to\infty}|\xi|^\beta|F(\xi)|>0$.
\end{enumerate}
\end{proposition}
\begin{proof}
Choose $\varphi\in C_c^\infty(\mathbb R;\mathbb R)$ nonnegative on $[0,\infty)$, at least one on $[0,1]$, and of integral zero. Such a function is obtained by subtracting from a suitable nonnegative test function a second test function with the same integral supported in $(-\infty,0)$. We have $|\widehat\varphi(t)|\le C_L\min(|t|,|t|^{-L})$ for $t\ne0$. By positivity, the support condition, Fourier inversion and Theorem~\ref{thm:frontera-q}, with $h=1/R$,
\[
 c_0 R^{-\beta}\le R^{-1}\int |\widehat\varphi(\xi/R)||F(\xi)|\,\mathrm{d}\xi.
\]

For $a\in(0,1)$ and $aR\ge1$, \eqref{eq:momentos-corona-homogenea} and $|F|\le1$ imply $\int_{|\xi|\le aR}|\xi||F|\le C(aR)^{2-\beta}$ (by summing over dyadic annuli, since $\beta<2$). Since $\widehat\varphi$ vanishes at zero, the contribution of this region to the integral multiplied by $R^{-1}$ is $\le C a^{2-\beta}R^{-\beta}$. For $A>1$, the rapid decay of $\widehat\varphi$ and \eqref{eq:momentos-corona-homogenea} give a contribution from the region $|\xi|>AR$ of

\[
 \le C_L R^{L-1}\sum_{j\ge0}(2^j AR)^{1-\beta-L}
 \le C'_L A^{1-\beta-L}R^{-\beta},
\]

with $L>1-\beta$. First choose $a$ sufficiently small and $A$ sufficiently large so that each contribution is at most $(c_0/4)R^{-\beta}$; then take $R_0$ sufficiently large. It follows that

\[
 R^{-1}\|\widehat\varphi\|_\infty\int_{\Omega_R}|F|\ge (c_0/2)R^{-\beta}.
\]

The upper bound in \eqref{eq:corona-frecuencial} follows by covering $\Omega_R$ with a fixed number of annuli of radii comparable to $R$. To prove \eqref{eq:nivel-frecuencial}, set $\Omega=\{u:a\le|u|\le A\}$ and $H_R(u)=R^\beta |F(Ru)|$ on $\Omega$. By \eqref{eq:corona-frecuencial}, $\int_\Omega H_R\ge c_1>0$; by the unweighted tail bound in Proposition~\ref{prop:cola-q} and $q\beta=2+\alpha$,

\[
 \int_\Omega H_R^q\,\mathrm{d}u
 = R^{q\beta-1}\int_{\Omega_R}|F|^q\,\mathrm{d}\xi\le C_1.
\]

Choose $d=c_1/(2|\Omega|)>0$. If $E_R=\{u\in\Omega:H_R(u)\ge d\}$, the integral over $\Omega\setminus E_R$ is at most $c_1/2$. Hölder's inequality gives

\[
 c_1/2\le\int_{E_R}H_R\le C_1^{1/q}|E_R|^{1-1/q}.
\]

Thus $|E_R|\ge m>0$ uniformly; the change of variables gives \eqref{eq:nivel-frecuencial}.

In particular, for every $p>0$,

\[
 \int_{\Omega_R}|\xi|^{p\beta-1}|F(\xi)|^p\,\mathrm{d}\xi
 =\int_\Omega |u|^{p\beta-1}H_R(u)^p\,\mathrm{d}u\ge c_p>0.
\]

Here $|u|^{p\beta-1}$ is bounded away from zero on $\Omega$, and we use \eqref{eq:nivel-frecuencial}. If $p\le q$, Hölder's inequality on the set of finite measure $\Omega$ and the $L^q$ bound for $H_R$ give the uniform upper bound. With $p=q$ and $q\beta-1=1+\alpha$, the critical integral is at most $AR$ times the energy over $\Omega_R$ and is bounded away from zero, giving the lower bound $c/R$. Applying this bound to the annulus at scale $R/a$ gives the lower bound for the tail at radius $R$; the upper bound is Proposition~\ref{prop:cola-q}.

To sum the critical lower bounds, fix $\lambda>A/a$ and take the disjoint annuli $\Omega_{R_0\lambda^j}$ contained in $\{1\le|\xi|\le T\}$ (increasing $R_0$ if necessary). The number of such annuli is comparable to $\log T$. For the upper bound when $0<p\le q$, Hölder's inequality and Proposition~\ref{prop:cola-q} give, on each dyadic annulus of radius $r\ge1$,

\[
 \int_{r\le|\xi|<2r}|\xi|^{p\beta-1}|F|^p
 \le C_p r^{p\beta-1}r^{1-p/q}(Cr^{-1-\alpha})^{p/q}\le C_p.
\]

Summing over $O(\log T)$ annuli gives the desired upper bound. For the lower bound for the distribution function, given small $t>0$, choose $R=(d/(2t))^{1/\beta}\ge R_0$ in \eqref{eq:nivel-frecuencial}; then $|F|\ge2t$ on a set of measure $\ge mR$. The upper bound for the distribution function is given by Proposition~\ref{prop:cola-q}. Failure of membership in Lorentz spaces with finite second index follows from the characterization in terms of the distribution function: $t|\{|F|>t\}|^\beta$ remains bounded away from zero as $t\downarrow0$, and its power $r>0$ is not integrable with respect to $\mathrm{d}t/t$ near zero. Finally, \eqref{eq:nivel-frecuencial} provides frequencies of modulus at least $aR$ at which $|\xi|^\beta|F(\xi)|\ge da^\beta$, which proves the assertion about the limit superior.

\end{proof}

\section{Endpoint scaling and optimal integrability}\label{sec:escala-frontera}

We average the coercivity estimates over indices $n$ comparable to $N$. We exclude the line $\beta=1$, on which the equilibrium is known explicitly.

By Proposition~\ref{prop:cola-q} and \eqref{eq:momentos-corona-homogenea}, summing over dyadic annuli and using $|F|\le1$ at low frequencies,
\begin{equation}\label{eq:momento-acumulado-q}
 \int_{|\xi|\le R}|\xi|^{2+\alpha}|F|^{q-1}\,\mathrm{d}\xi\le CR^{1+\beta},\qquad R\ge1.
\end{equation}
If $\beta<1$, $\int_{|\xi|\le R}|F|\le CR^{1-\beta}$. If $1<\beta<2$,
\begin{equation}\label{eq:momentos-cancelacion-q}
 \int_{|\xi|>R}|F|\,\mathrm{d}\xi\le CR^{1-\beta},\qquad
 \int_{|\xi|\le R}|\xi||F|\,\mathrm{d}\xi\le CR^{2-\beta}.
\end{equation}

\begin{lemma}[Averages of the modulus of the Fourier transform]\label{lem:muestras-q}
If $\beta<1$, then for every integer $N\ge1$,
\begin{equation}\label{eq:muestras-q}
 \sup_{\xi\in\mathbb R}\frac1N\sum_{n=N}^{2N-1}|F(\xi\pm n)|\le C N^{-\beta},
\end{equation}
for either choice of sign.
\end{lemma}
\begin{proof}
Fix $\vartheta\in C_c^\infty(\mathbb R)$ equal to one in a neighborhood of $I$. By Fourier inversion and Fubini's theorem, $F=\widehat\vartheta*F$. For either sign, set
\[
 S_N(\xi,\eta)=\sum_{n=N}^{2N-1}|\widehat\vartheta(\xi\pm n-\eta)|.
\]
The rapid decay of $\widehat\vartheta$ and the unit spacing of the sampling points give $0\le S_N\le C_\vartheta$, uniformly in $N,\xi,\eta$. By Tonelli's theorem, $\int S_N(\xi,\eta)\,\mathrm{d}\eta=N\|\widehat\vartheta\|_1$. Proposition~\ref{prop:cola-q} implies, by integrating the distribution bound $|\{|F|>t\}|\le Ct^{-1/\beta}$, that $\int_A|F|\le C|A|^{1-\beta}$. Applying this estimate to the sets $\{S_N(\xi,\cdot)>t\}$ and integrating over $0<t<C_\vartheta$, we obtain by Hölder's inequality in $t$
\[
 \int |F(\eta)|S_N(\xi,\eta)\,\mathrm{d}\eta
 \le C C_\vartheta^\beta(N\|\widehat\vartheta\|_1)^{1-\beta}.
\]
By the convolution identity, the sum of the sampled values of $|F|$ is at most $\int |F(\eta)|S_N(\xi,\eta)\,\mathrm{d}\eta$. Dividing by $N$ gives \eqref{eq:muestras-q}.
\end{proof}

Fix a real-valued, nonnegative and nonzero $a\in C_c^\infty((1,2))$. For sufficiently large integers $N$, define

\[
a_{n,N}=\frac{a(n/N)}{\sum_{k\in\mathbb Z}a(k/N)},\qquad
B_N^\pm(\xi)=\sum_n a_{n,N}F(\xi\pm n).
\]

The coefficients are nonnegative, sum to one, and only indices $N<n<2N$ contribute. By convergence of Riemann sums, the denominator is comparable to $N$. In what follows, the smooth average is used only for sufficiently large $N$.

\begin{lemma}[Weighted averages of translates]\label{lem:muestras-suaves-q}
For every sufficiently large $N$,

\begin{equation}\label{eq:muestras-suaves-q}
\sup_{\xi\in\mathbb R}|B_N^\pm(\xi)|\le C_a N^{-\beta}.
\end{equation}

\end{lemma}
\begin{proof} Let $T_N(x)=\sum_n a_{n,N}e^{-2\pi i n x}$. For each integer $L\ge1$, the sum of the moduli of the discrete differences of order $L$ of $a_{n,N}$ is $O_{a,L}(N^{-L})$: each difference is $O_{a,L}(N^{-L-1})$ by repeated application of the fundamental theorem of calculus, and there are only $O_L(N)$ indices. Multiplication of $T_N$ by $(1-e^{-2\pi i x})^L$ and shifts of the summation indices yield the sum of these differences. Since also $|T_N|\le1$,

\[
|T_N(x)|\le C_{a,L}(1+N\operatorname{dist}(x,\mathbb Z))^{-L}.
\]

By Fubini's theorem, $B_N^+(\xi)=\int e^{-2\pi i x\xi}T_N(x)\,\mathrm{d}\mu(x)$, and for $B_N^-$ we use $\overline{T_N}$. On $I$, the distance to $\mathbb Z$ equals the distance to $\partial I$. The upper mass bound gives $\mu\{\operatorname{dist}(x,\partial I)\le r\}\le Cr^\beta$ for $0<r\le1$ (increasing the constant outside the small-scale range). Splitting into the region at distance less than $N^{-1}$ from the endpoints and the spatial annuli of radii $2^j/N$, with $L>\beta$, gives

\[
\int|T_N|\,\mathrm{d}\mu\le C N^{-\beta}\left(1+\sum_{j\ge0}2^{j(\beta-L)}\right)\le C N^{-\beta}.
\]

\end{proof}

\begin{proposition}[Averaged mixed coercivity]\label{prop:coercividad-promediada-q}
Write $S_n=|F(\xi+n)|+|F(\xi)|$, with the convention of Theorem~\ref{thm:coercividad-q} at common zeros. If $(q,\alpha)\in\mathcal A$, $\beta\ne1$, then, for sufficiently large $N$,

\begin{equation}\label{eq:coercividad-promediada-suave-q}
\sum_n a_{n,N}\int_{|\xi|\ge4N}|\xi|^{2+\alpha}S_n^{q-2}|\Delta_nF|^2\,\mathrm{d}\xi\le CN.
\end{equation}

If $\beta<1$, we also have, for every integer $N\ge1$,
\begin{equation}\label{eq:coercividad-promediada-q}
 \frac1N\sum_{n=N}^{2N-1}\int_{|\xi|\ge4N}|\xi|^{2+\alpha}S_n^{q-2}|\Delta_nF|^2\,\mathrm{d}\xi\le CN.
\end{equation}
\end{proposition}
\begin{proof}
The same proof applies to both averages: in the uniform case we set $a_{n,N}=N^{-1}$ for $N\le n<2N$ (and zero otherwise), and the bound for the complex averages $B_N^\pm$ follows from Lemma~\ref{lem:muestras-q}. In the smooth case we use Lemma~\ref{lem:muestras-suaves-q}. We fix $N$ before letting $h\downarrow0$. In the notation of Theorem~\ref{thm:coercividad-q}, with $A_h=wW_h$, $W_h=1-\widehat\rho_h$, $S_n=|F(\xi+n)|+|F(\xi)|$ and $\Delta_nF=F(\cdot+n)-F$, the identity for $D_{n,h}$ in its proof and the $o_n(h^2)$ refinement of \eqref{eq:variacion-q-local} give $\sum_n a_{n,N}\int D_{n,h}\le o_N(h^2)$. All terms are integrable for $h>0$, as justified in Theorem~\ref{thm:coercividad-q}.

On $|\xi|\ge4N$, $|\xi+n|\asymp|\xi|$ and $|\xi+n|\ge2N$. Lemma~\ref{lem:monotonia-q} and \eqref{eq:conmutador-homogeneo} imply

\[
D_{n,h}\ge cA_h(\xi)S_n^{q-2}|\Delta_nF|^2-CN^2h^2|\xi|^\alpha S_n^q.
\]

The integral of the error over this region is $O(Nh^2)$ uniformly in $n$, by applying the original tail bound to both frequency translates.

On the low-frequency region $E_N=\{|\xi|<4N\}$, we expand the integrand:

\begin{align*}
 D_{n,h}={}&A_h(\xi)|F(\xi)|^q+A_h(\xi+n)|F(\xi+n)|^q\\
 &-\operatorname{Re}\big[A_h(\xi)\overline{J_q(F(\xi))}F(\xi+n)\big]\\
 &-\operatorname{Re}\big[A_h(\xi+n)\overline{J_q(F(\xi+n))}F(\xi)\big].
\end{align*}

We discard the nonnegative diagonal terms. For the first mixed term, we average before taking the modulus. The bound $|B_N^+|\le CN^{-\beta}$, valid for both averages, together with \eqref{eq:momento-acumulado-q} and the bound on $A_h$, gives

\[
\left|\int_{E_N}A_h(\xi)\overline{J_q(F(\xi))}B_N^+(\xi)\,\mathrm{d}\xi\right|\le Ch^2N^{-\beta}N^{1+\beta}=Ch^2N.
\]

For the second mixed term, set $u=\xi+n$. Its domain becomes $E_N+n$, which depends on $n$. We replace this domain by $E_N$ and estimate the error on the symmetric difference. On $(E_N+n)\triangle E_N$ we have

\[
2N\le|u|,|u-n|\le6N.
\]

Indeed, one of the two moduli is at least $4N$, they differ by at most $n<2N$, and one is less than $4N$. By Young's inequality for products $|F(u)|^{q-1}|F(u-n)|\le C_q(|F(u)|^q+|F(u-n)|^q)$ and the unweighted tail bound in Proposition~\ref{prop:cola-q}, the absolute error of this replacement is

\[
\le Ch^2N^{2+\alpha}\int_{|v|\ge2N}|F(v)|^q\,\mathrm{d}v\le Ch^2N.
\]

This bound is uniform in $n$. On the common domain $E_N$, the average is now

\[
\int_{E_N} A_h(u)\overline{J_q(F(u))} B_N^-(u)\,\mathrm{d}u,
\]

whose modulus is $\le Ch^2N$ by the preceding argument. Hence $\sum_n a_{n,N}\int_{E_N}D_{n,h}\ge-Ch^2N$.

Combining the two regions with the first variation,

\[
\sum_n a_{n,N}\int_{|\xi|\ge4N}A_h(\xi)S_n^{q-2}|\Delta_nF|^2\,\mathrm{d}\xi\le CNh^2+o_N(h^2).
\]

Divide by $h^2$ and apply Fatou's lemma to the nonnegative integrand, with $N$ fixed. The limit $h^{-2}A_h(\xi)\to (2\pi^2/3)|\xi|^{2+\alpha}$ gives \eqref{eq:coercividad-promediada-suave-q}. The bounds are uniform in $N$; the limit is taken for each fixed $N$.

\end{proof}

\noindent\emph{Two consequences.}

(i) If $q>2$, $S_n^{q-2}|\Delta_nF|^2\ge |\Delta_nF|^q$. In \eqref{eq:coercividad-promediada-suave-q} (and in \eqref{eq:coercividad-promediada-q} when $\beta<1$), we may replace the integrand by $|\xi|^{q\beta}|\Delta_nF|^q$.

(ii) If $1<q<2$ (so that $\alpha=0$, $1<\beta=2/q<2$), suppose that for some $0\le\gamma<\beta$,

\begin{equation}\label{eq:hipotesis-decaimiento-q}
|F(\xi)|\le C_\gamma(1+|\xi|)^{-\gamma}.
\end{equation}

On $|\xi|\ge4N$, $S_n\le C_\gamma'|\xi|^{-\gamma}$. Since $q-2<0$, wherever $S_n>0$ we have $S_n^{q-2}\ge c_\gamma|\xi|^{(2-q)\gamma}$. Setting

\begin{equation}\label{eq:delta-decaimiento-q}
\delta=1+\frac{2-q}{2}\gamma\le\beta,
\end{equation}

we obtain

\begin{equation}\label{eq:coercividad-promediada-subq}
\sum_n a_{n,N}\int_{|\xi|\ge4N}|\xi|^{2\delta}|\Delta_nF|^2\,\mathrm{d}\xi\le C_\gamma N.
\end{equation}

At common zeros both integrands are defined to be zero. The case $\gamma=0$ is available because $|F|\le1$.

\subsection{Localized estimates near the endpoints}

We combine these two consequences using the following auxiliary parameters. In the case $q>2$ set $p_*=q$ and $\delta=\beta$; in the case $1<q<2$ set $p_*=2$ and take $\delta$ from \eqref{eq:delta-decaimiento-q} under assumption \eqref{eq:hipotesis-decaimiento-q}. In both cases, $0<\delta\le\beta$ and

\begin{equation}\label{eq:promedio-potencia-q}
\sum_n a_{n,N}\int_{|\xi|\ge4N}|\xi|^{p_*\delta}|\Delta_nF|^{p_*}\,\mathrm{d}\xi\le C N.
\end{equation}

For $1<q<2$, all constants in this section may depend on $\gamma$ and on the constant in \eqref{eq:hipotesis-decaimiento-q}.
\begin{theorem}[Uniform estimates under rescaling]\label{thm:reescalamiento-q}
With $p_*,\delta$ defined above, let $\phi\in C_c^\infty((0,\infty))$ and $\sigma_N=\phi(N\cdot)\mu$. For sufficiently large $N$ (depending on the cutoff),

\begin{equation}\label{eq:escala-frontera-q}
\int_{\mathbb R}(N+|\xi|)^{p_*\delta}|\widehat{\sigma_N}(\xi)|^{p_*}\,\mathrm{d}\xi\le C N.
\end{equation}

In particular,

\begin{equation}\label{eq:decaimiento-pieza-q}
|\widehat{\sigma_N}(\xi)|\le C(N+|\xi|)^{-\delta},\qquad \xi\in\mathbb R.
\end{equation}

If $q>2$, then $\widetilde\sigma_N=N^\beta(x\mapsto Nx)_\#\sigma_N$ satisfies
\begin{equation}\label{eq:escala-normalizada-q}
 \int (1+|\eta|)^{2+\alpha}|\widehat{\widetilde\sigma_N}(\eta)|^q\,\mathrm{d}\eta\le C.
\end{equation}
By symmetry, the same assertions hold for $\phi(N(1-\cdot))\mu$. We do not require $\phi$ to be nonnegative.

\end{theorem}
\begin{proof} Define

\[
P_N(x)=\sum_n a_{n,N}(1-\cos(2\pi nx)),\qquad
G_N=\widehat{P_N\mu}=F-\tfrac12(B_N^++B_N^-).
\]

Riemann sums and differentiation with respect to $t$ yield convergence in $C^m$ on compact sets, for each $m\ge0$,

\[
P_N(t/N)\longrightarrow P(t):=\frac{\int_1^2 a(s)(1-\cos(2\pi st))\,\mathrm{d}s}{\int_1^2a(s)\,\mathrm{d}s}.
\]

If $t>0$, then $P(t)>0$, because $a$ is positive on some open interval and $\cos(2\pi st)$ is not identically one on that interval. Hence the quotient $m_N(t)=\phi(t)/P_N(t/N)$, extended by zero outside a compact neighborhood of the support of $\phi$ contained in $(0,\infty)$, has fixed support and uniformly bounded $C^m$ seminorms. For sufficiently large $N$,

\[
\sigma_N=m_N(N\cdot)P_N\mu,\qquad
\widehat{\sigma_N}=K_N*G_N,\qquad K_N(\xi)=N^{-1}\widehat m_N(\xi/N).
\]

The uniform bounds on the profiles imply, for each $L\ge1$ and $j=0,1$,

\begin{equation}\label{eq:nucleo-escala-q}
|K_N^{(j)}(\xi)|\le C_L N^{-1-j}(1+|\xi|/N)^{-L}.
\end{equation}

\emph{High frequencies of $G_N$.} Applying Jensen's inequality to the expression for $G_N$ as an average of forward and backward differences, using \eqref{eq:promedio-potencia-q}, and changing variables to $u=\xi-n$ for the backward differences (if $|\xi|\ge6N$, then $|u|\ge4N$ and $|\xi|\asymp|u|$), we obtain

\begin{equation}\label{eq:promedio-cola-q}
\int_{|\xi|\ge6N}(N+|\xi|)^{p_*\delta}|G_N(\xi)|^{p_*}\,\mathrm{d}\xi\le CN.
\end{equation}

Write $G_N^{\rm hi}=G_N\mathbf1_{\{|\xi|\ge6N\}}$ and $G_N^{\rm lo}=G_N-G_N^{\rm hi}$. Since $N+|\xi|\le(N+|\eta|)(1+|\xi-\eta|/N)$, the weighted Young inequality and \eqref{eq:nucleo-escala-q} give

\begin{equation}\label{eq:localizacion-alta-q}
\|(N+|\cdot|)^\delta(K_N*G_N^{\rm hi})\|_{p_*}
\le\|(1+|\cdot|/N)^\delta K_N\|_1\|(N+|\cdot|)^\delta G_N^{\rm hi}\|_{p_*}
\le CN^{1/p_*}.
\end{equation}

\emph{Low frequencies: $\beta<1$.} By \eqref{eq:momentos-corona-homogenea} and \eqref{eq:muestras-suaves-q},

\[
\int_{|\eta|<6N}|G_N(\eta)|\,\mathrm{d}\eta\le C N^{1-\beta}.
\]

For $|\eta|<6N$ we have $1+|\xi|/N\le7(1+|\xi-\eta|/N)$; consequently,

\begin{equation}\label{eq:localizacion-baja-q}
|K_N*G_N^{\rm lo}(\xi)|\le C_L N^{-\beta}(1+|\xi|/N)^{-L}.
\end{equation}

\emph{Low frequencies: $1<\beta<2$.} In this case the preceding bound for the integral of the modulus of $G_N^{\rm lo}$ need not hold. Instead, we use cancellation at $0$ in the spatial variable. Indeed, $F\in L^1$, so $G_N\in L^1$, and by Fourier inversion and $P_N(0)=0$,

\begin{equation}\label{eq:cancelacion-promedio-q}
\int_{\mathbb R}G_N(\eta)\,\mathrm{d}\eta=(P_N f)(0)=0.
\end{equation}

By \eqref{eq:momentos-cancelacion-q}, translations by less than $2N$ in absolute value and the expression for $G_N$,

\begin{equation}\label{eq:promedio-cola-l1-q}
\int_{|\eta|\ge6N}|G_N(\eta)|\,\mathrm{d}\eta\le C N^{1-\beta}.
\end{equation}

On the other hand, \eqref{eq:momentos-cancelacion-q} and the bound for the smooth average \eqref{eq:muestras-suaves-q} give

\begin{equation}\label{eq:promedio-momento-q}
\begin{aligned}
\int_{|\eta|<6N}|\eta||G_N(\eta)|\,\mathrm{d}\eta
&\le \int_{|\eta|<6N}|\eta||F(\eta)|\,\mathrm{d}\eta
+C N^{-\beta}\int_{|\eta|<6N}|\eta|\,\mathrm{d}\eta\\
&\le C N^{2-\beta}.
\end{aligned}
\end{equation}

By \eqref{eq:cancelacion-promedio-q},

\[
\begin{aligned}
(K_N*G_N^{\rm lo})(\xi)
&=\int_{|\eta|<6N}[K_N(\xi-\eta)-K_N(\xi)]G_N(\eta)\,\mathrm{d}\eta\\
&\quad-K_N(\xi)\int_{|\eta|\ge6N}G_N(\eta)\,\mathrm{d}\eta.
\end{aligned}
\]

For the first term, the fundamental theorem of calculus and \eqref{eq:nucleo-escala-q} give

\[
|K_N(\xi-\eta)-K_N(\xi)|\le C_L N^{-2}|\eta|(1+|\xi|/N)^{-L},\quad |\eta|<6N,
\]

since the points on the segment joining $\xi$ and $\xi-\eta$ are at distance less than $6N$ from $\xi$. By \eqref{eq:promedio-momento-q}, the first term is bounded by the right-hand side of \eqref{eq:localizacion-baja-q}; the second, by \eqref{eq:nucleo-escala-q} and \eqref{eq:promedio-cola-l1-q}, satisfies the same bound. Thus \eqref{eq:localizacion-baja-q} also holds if $\beta>1$.

\emph{Completion of the integral estimate.} Choose $L$ with $p_*(L-\delta)>1$. From \eqref{eq:localizacion-baja-q} and the change of variable $\xi=N\eta$ we deduce

\[
\int (N+|\xi|)^{p_*\delta}|K_N*G_N^{\rm lo}(\xi)|^{p_*}\,\mathrm{d}\xi
\le C N^{1+p_*(\delta-\beta)}\le CN.
\]

Combining this with \eqref{eq:localizacion-alta-q} gives \eqref{eq:escala-frontera-q}.

\emph{Reproducing formula and pointwise bound.} Define $\tau_N=N^\delta(x\mapsto Nx)_\#\sigma_N$. Its support lies in the fixed compact set $\operatorname{supp}\phi$, and $\widehat{\tau_N}(\eta)=N^\delta\widehat{\sigma_N}(N\eta)$. By \eqref{eq:escala-frontera-q},

\[
\|(1+|\cdot|)^\delta\widehat{\tau_N}\|_{p_*}^{p_*}
=N^{-1}\int (N+|\xi|)^{p_*\delta}|\widehat{\sigma_N}(\xi)|^{p_*}\,\mathrm{d}\xi\le C.
\]

Let $\chi_0\in C_c^\infty(\mathbb R)$ equal one on the fixed compact set. Since $\chi_0\tau_N=\tau_N$, we have $\widehat{\tau_N}=\widehat{\chi_0}*\widehat{\tau_N}$. The inequality $1+|\eta|\le(1+|\eta-\zeta|)(1+|\zeta|)$ and Hölder's inequality with exponents $p_*,p_*'$ give

\[
\sup_\eta (1+|\eta|)^\delta|\widehat{\tau_N}(\eta)|
\le \|(1+|\cdot|)^\delta\widehat{\chi_0}\|_{p_*'}\|(1+|\cdot|)^\delta\widehat{\tau_N}\|_{p_*}\le C.
\]

For $q>2$ we have $\tau_N=\widetilde\sigma_N$, and the last norm identity gives \eqref{eq:escala-normalizada-q}. Returning to the original scale gives \eqref{eq:decaimiento-pieza-q}. By symmetry of $\mu$, the right endpoint piece $\sigma_N^{\rm r}=\phi(N(1-\cdot))\mu$ satisfies $\widehat{\sigma_N^{\rm r}}(\xi)=e^{-2\pi i\xi}\widehat{\sigma_N}(-\xi)$. The moduli agree at opposite frequencies, even for complex $\phi$; the weights in the estimates are even.
\end{proof}

\subsection{Optimal integrability and the distribution function of the density}

\begin{proposition}[Critical and subcritical integrability]\label{prop:integrabilidad-q}
If $2+\alpha<q<6+2\alpha$, let $r_{q,\alpha}=1/(1-\beta)=q/(q-2-\alpha)$. Then
\begin{equation}\label{eq:integrabilidad-q-optima}
 f\in L^{r_{q,\alpha},\infty}(I)\setminus L^{r_{q,\alpha}}(I),\qquad
 f\in L^r(I)\ \Longleftrightarrow\ r<r_{q,\alpha}\quad(1\le r\le\infty).
\end{equation}
More precisely, there exist $c,C,\lambda_0>0$ such that
\begin{equation}\label{eq:distribucion-q}
 c\lambda^{-r_{q,\alpha}}\le |\{x\in I:f(x)>\lambda\}|\le C\lambda^{-r_{q,\alpha}},\qquad \lambda\ge\lambda_0.
\end{equation}
There also exist $c',C',h_0>0$ such that
\begin{equation}\label{eq:divergencia-critica-q}
 c'\log(1/h)\le\int_h^{1-h} f^{r_{q,\alpha}}\,\mathrm{d}x\le C'\log(1/h),\qquad 0<h<h_0.
\end{equation}
\end{proposition}
\begin{proof}
The existence of $f$ follows from Corollary~\ref{cor:absoluta-q}. Choose $t$ with $\max(1,q/(3+\alpha))<t<\min(2,q/(2+\alpha))$, which is possible for $2+\alpha<q<6+2\alpha$, and set $v=t/(t-1)>r_{q,\alpha}$. By \eqref{eq:escala-normalizada-q} and Hölder's inequality,
\[
 \int |\widehat{\widetilde\sigma_N}|^t\le C_{q,\alpha,t,\phi}
 \left(\int (1+|\eta|)^{-(2+\alpha)t/(q-t)}\,\mathrm{d}\eta\right)^{1-t/q}<\infty
\]
uniformly in $N\ge N_0$, since $(3+\alpha)t>q$. The Hausdorff--Young inequality for the inverse Fourier transform \cite[Chapter 2]{Grafakos2014}, $\|\mathcal F^{-1}G\|_{t'}\le C_t\|G\|_t$ for $1<t\le2$, $t'=t/(t-1)$, gives a function in $L^v$ that coincides with $\widetilde\sigma_N$ in the sense of distributions. Thus the measure has a density with uniformly bounded $L^v$ norm. Choose $\phi$ equal to one on $[1,2]$ and compactly supported in $(1/2,3)$. On the interval where the cutoff equals one, the rescaled density is $N^{\beta-1} f(y/N)$. The bound on its $L^v([1,2])$ norm and the change of variable $y=Nx$ give
\begin{equation}\label{eq:coronas-lv-q}
 \int_{1/N}^{2/N} f^v\,\mathrm{d}x\le C_{q,\alpha,v} N^{v(1-\beta)-1},\qquad N\ge N_0.
\end{equation}
On compact subsets of the interior we have $L^v$ integrability: for $\zeta\in C_c^\infty((0,1))$, Lemma~\ref{lem:multiplicacion-local-q} implies $(1+|\xi|)^\beta\widehat{\zeta\mu}\in L^q$. The same argument using Hölder's and Hausdorff--Young inequalities gives $\zeta f\in L^v$. Thus, after increasing the constant, \eqref{eq:coronas-lv-q} holds for $N=2^j$, $j\ge2$, even if $N<N_0$.

For $J_j=[2^{-j},2^{1-j}]$, $j\ge2$, Chebyshev's inequality and \eqref{eq:coronas-lv-q} give
\[
 |\{x\in J_j:f(x)>\lambda\}|\le C_{q,\alpha,v}\min(2^{-j},\lambda^{-v}2^{j(v(1-\beta)-1)}).
\]
Since $v(1-\beta)>1$, for sufficiently large $\lambda$ choose $J$ with $2^J\le\lambda^{1/(1-\beta)}<2^{J+1}$. Sum the second bound for $j\le J$ and the first for $j>J$:
\[
 \sum_{2\le j\le J}\lambda^{-v}2^{j(v(1-\beta)-1)}+\sum_{j>J}2^{-j}
 \le C_{q,\alpha,v}\big(\lambda^{-v}2^{J(v(1-\beta)-1)}+2^{-J}\big)
 \le C_{q,\alpha,v}\lambda^{-1/(1-\beta)}.
\]
Increasing the constant covers the remaining bounded range of $\lambda\ge1$. The intervals $J_j$ cover $(0,1/2]$, and we use symmetry for the other half. For $0<\lambda<1$ the length of $I$ suffices. This gives the upper bound in \eqref{eq:distribucion-q}.

By Theorem~\ref{thm:frontera-q} there exist $c_0,C_0>0$ with $c_0 h^\beta\le\mu([0,h])\le C_0 h^\beta$ for sufficiently small $h$. Choose $\vartheta=2^{-k}$, with $k\ge1$ a fixed integer, such that $C_0\vartheta^\beta\le c_0/2$. For sufficiently small $h=2^{-j}$, the interval $A_h=[\vartheta h,h]$ is a union of $k$ dyadic annuli and satisfies
\[
 \int_{A_h} f\,\mathrm{d}x\ge(c_0/2)h^\beta,\qquad
 \int_{A_h} f^v\,\mathrm{d}x\le C_{q,\alpha,v,\vartheta}h^{1-v(1-\beta)}.
\]
The first bound follows by subtracting the endpoint masses, and the second from \eqref{eq:coronas-lv-q} summed over the $k$ annuli. Let $E_h=\{x\in A_h:f(x)>(c_0/4)h^{\beta-1}\}$. The integral of $f$ over $A_h\setminus E_h$ is at most $(c_0/4)h^\beta$, so Hölder's inequality gives
\[
 (c_0/4)h^\beta\le\int_{E_h} f\,\mathrm{d}x
 \le C_{q,\alpha,v,\vartheta}^{1/v}h^{1/v-(1-\beta)}|E_h|^{1-1/v}.
\]
This implies $|E_h|\ge c h$. Given sufficiently large $\lambda$, choose dyadic $h$ such that $\lambda\le(c_0/4)h^{\beta-1}<2^{1-\beta}\lambda$. We obtain $|\{f>\lambda\}|\ge|E_h|\ge c\lambda^{-r_{q,\alpha}}$, as required. The upper bound is precisely the condition for membership in $L^{r_{q,\alpha},\infty}(I)$. For $1\le r<\infty$, the identity
\[
 \int_I f^r\,\mathrm{d}x=r\int_0^\infty\lambda^{r-1}|\{f>\lambda\}|\,\mathrm{d}\lambda
\]
and the two distribution bounds show that the integral is finite exactly when $r<r_{q,\alpha}$. The lower bound also rules out $L^\infty$. This proves \eqref{eq:integrabilidad-q-optima}.

Finally, by Hölder's inequality and \eqref{eq:coronas-lv-q}, the integral of $f^{r_{q,\alpha}}$ over each $J_j$ is uniformly bounded (since $r_{q,\alpha}(1-\beta)=1$). Summing over the annuli that intersect $[h,1/2]$ and reflecting gives the upper bound in \eqref{eq:divergencia-critica-q}. For the lower bound, Hölder's inequality and the lower mass bound on $[\vartheta h,h]$ give $\int_{\vartheta h}^h f^{r_{q,\alpha}}\,\mathrm{d}x\ge c''>0$ for every sufficiently small $h$. In particular, the disjoint annuli $[\vartheta^{j+1}h_0,\vartheta^jh_0]$ contained in $[h,h_0]$, with fixed $h_0<1/2$, each give a uniform contribution. Their number is comparable to $\log(1/h)$ for sufficiently small $h$, proving the lower bound.
\end{proof}

\begin{corollary}[Pointwise upper bound]\label{cor:cota-puntual-q}
If $2+\alpha<q<3+\alpha$, the density $f$ has a continuous representative on $(0,1)$ and satisfies
\[
 0\le f(x)\le C\operatorname{dist}(x,\partial I)^{\beta-1},\qquad x\in(0,1).
\]
Moreover, $f\in C^{0,\gamma}_{\mathrm{loc}}((0,1))$ for $0<\gamma<(3+\alpha)/q-1$.
\end{corollary}
\begin{proof}
By \eqref{eq:escala-normalizada-q} and Hölder's inequality,
\[
 \int |\widehat{\widetilde\sigma_N}|\le C_{q,\alpha,\phi}
 \left(\int (1+|\eta|)^{-(2+\alpha)/(q-1)}\,\mathrm{d}\eta\right)^{1-1/q}.
\]
The integral is finite for $q<3+\alpha$. Fourier inversion gives a uniformly bounded continuous representative of the rescaled density. With $\phi=1$ on $[1,2]$, the change of variable used in \eqref{eq:coronas-lv-q} gives $f(x)\le C N^{1-\beta}$ on $[1/N,2/N]$ for $N\ge N_0$. The dyadic annuli cover a neighborhood of zero; symmetry gives the bound near one. For a fixed localization $\zeta\in C_c^\infty((0,1))$, Lemma~\ref{lem:multiplicacion-local-q} allows us to apply the same argument using Hölder's inequality and Fourier inversion to $\widehat{\zeta\mu}$, giving continuity and boundedness on compact subsets of the interior. The continuous representatives agree on overlaps because they coincide almost everywhere. Finally, Hölder's inequality gives $\int(1+|\xi|)^\gamma |\widehat{\zeta\mu}|<\infty$ if $(2+\alpha-q\gamma)/(q-1)>1$; the inversion formula and $|e^{2\pi it\xi}-1|\le C_\gamma|t\xi|^\gamma$ give local Hölder regularity.
\end{proof}

\begin{corollary}[The autoconvolution problem]\label{cor:autoconvolucion-q4}
There exists a unique probability density $f_4$ supported on $I$ minimizing $\|f*f\|_2^2$. It satisfies
\[
 f_4\in H^s_{\mathrm{loc}}((0,1))\ (0\le s<1/4),\qquad
 f_4\in L^{2,\infty}(I)\setminus L^2(I).
\]
The mass of $f_4$ near each endpoint is comparable to $h^{1/2}$, and $\int_h^{1-h} f_4^2\,\mathrm{d}x\asymp\log(1/h)$ as $h\downarrow0$.
\end{corollary}
\begin{proof}
Lemma~\ref{lem:relajacion} identifies the optimal values, and Corollary~\ref{cor:absoluta-q} provides a density for the minimizer of the relaxed problem. Uniqueness follows from Proposition~\ref{prop:equilibrio-homogeneo}. The remaining assertions are the specializations to $(q,\alpha)=(4,0)$ of that corollary, Theorem~\ref{thm:frontera-q} and Proposition~\ref{prop:integrabilidad-q}.
\end{proof}

In particular, the infimum of the fourth-power energy over probability densities in $L^2(I)$ is $M_4$, since this class contains the smooth densities in Lemma~\ref{lem:relajacion} and is contained in the class of probability measures. However, it is not attained in $L^2(I)$: by uniqueness, a density attaining it would coincide with $f_4$, contradicting Corollary~\ref{cor:autoconvolucion-q4}.

\begin{example}[Autoconvolution with a homogeneous weight]
For $q=4$ and $0\le\alpha<2$, the measure minimizing the square of the homogeneous seminorm $\|\cdot\|_{\dot H^{\alpha/2}}$ of $\mu*\mu$ has density $f_{4,\alpha}$ and satisfies
\[
 \mu_{4,\alpha}([0,h])\asymp h^{(2+\alpha)/4},\qquad
 f_{4,\alpha}\in L^{4/(2-\alpha),\infty}(I)\setminus L^{4/(2-\alpha)}(I).
\]
These conclusions are the specializations of Theorem~\ref{thm:frontera-q} and Proposition~\ref{prop:integrabilidad-q}. For $\alpha=0$ there is no minimizer in $L^2(I)$, whereas for every $0<\alpha<2$ there is one. This latter membership already follows from the global tail bound; the integrability classification also determines its exact critical exponent. For example, for $\alpha=1$ the mass near the endpoints is of order $h^{3/4}$, and the density belongs to $L^{4,\infty}\setminus L^4$ and to $H^s_{\mathrm{loc}}$ for $s<1/2$. On the line $\alpha=2$, Proposition~\ref{prop:uniforme-critica} gives $f_{4,2}=\mathbf1_I$ and $M_{4,2}=1/(2\pi^2)$. For $2<\alpha<6$, Theorem~\ref{thm:frontera-q} gives the same mass estimate $h^{(2+\alpha)/4}$, now with a continuous density vanishing at both endpoints and optimal global Hölder exponent $(\alpha-2)/4$. For example, $\alpha=4$ corresponds to minimizing $\|\mu*\mu\|_{\dot H^2}^2$; the equilibrium has mass near the endpoints of order $h^{3/2}$ and a globally Hölder continuous density of order $1/2$.
\end{example}

\section{Fourier decay and the spectrum of the equilibrium measure}\label{sec:espectro}

\begin{theorem}[Optimal decay exponent]\label{thm:decaimiento-q}
For $(q,\alpha)\in\mathcal A$, the following estimates hold with constants depending on the parameters:
\[
 |F(\xi)|\le\begin{cases}
 C(1+|\xi|)^{-\beta}\log(2+|\xi|),&q>2,\ \beta\ne1,\\
 C(1+|\xi|)^{-1},&\beta=1,\\
 C_{q,\varepsilon}(1+|\xi|)^{-\beta+\varepsilon},&1<q<2,\ \varepsilon>0.
 \end{cases}
\]
The optimal decay exponent $\beta$ is the supremum of all $\gamma\ge0$ such that $|F(\xi)|\le C_\gamma(1+|\xi|)^{-\gamma}$ on $\mathbb R$. Away from the line $\beta=1$, the question of attainment is left open.
\end{theorem}
\begin{proof}
We first treat $\beta\ne1$ and use $p_*,\delta$ from Theorem~\ref{thm:reescalamiento-q}; for $q<2$ we temporarily assume \eqref{eq:hipotesis-decaimiento-q}.
For any $\psi\in C_c^\infty((0,1))$ we have

\begin{equation}\label{eq:decaimiento-interior-q}
|\widehat{\psi\mu}(\xi)|\le C_{\psi}(1+|\xi|)^{-\delta}.
\end{equation}

Indeed, the global coercivity estimate \eqref{eq:coercividad-q}, with $n=1$, implies $(1+|\cdot|)^\delta\Delta_1F\in L^{p_*}$: for $q>2$ this follows from $|\Delta_1F|\le S_1$; for $q<2$ it follows from \eqref{eq:hipotesis-decaimiento-q}, as in the derivation of \eqref{eq:coercividad-promediada-subq} on $|\xi|\ge2$. On bounded frequency intervals we use $|F|\le1$. Lemma~\ref{lem:multiplicacion-local-q} gives $(1+|\cdot|)^\delta\widehat{\psi\mu}\in L^{p_*}$. The reproducing formula with a fixed cutoff, as in Theorem~\ref{thm:reescalamiento-q}, yields \eqref{eq:decaimiento-interior-q}.

We now choose an even, nonnegative function $\rho\in C_c^\infty(\mathbb R)$, equal to one on $[-1,1]$, zero for $|t|\ge2$, and nonincreasing for $t\ge0$. For $t>0$ let $\phi(t)=\rho(t)-\rho(2t)$ and extend it by zero for $t\le0$. Then $\phi\in C_c^\infty((0,\infty))$, $\phi\ge0$ and, for each $x>0$,

\[
\sum_{j\ge J}\phi(2^jx)=\rho(2^Jx).
\]

We take $J$ sufficiently large to apply \eqref{eq:decaimiento-pieza-q} with $N=2^j$ and to ensure that the endpoint regions are disjoint. Define the interior cutoff by $\psi(x)=1-\rho(2^Jx)-\rho(2^J(1-x))$ on $I$ and extend it by zero outside the interval; it is a test function compactly supported in $(0,1)$. Since the measure has no atoms at the endpoints, the preceding partition gives the identity of measures

\begin{equation}\label{eq:particion-frontera-q}
\mu=\psi\mu+\sum_{j\ge J}\big[\phi(2^j\cdot)\mu+\phi(2^j(1-\cdot))\mu\big].
\end{equation}

The series converges in total variation, since the endpoint terms are positive measures whose masses form a summable series by telescoping and monotone convergence. In particular, we may take the Fourier transform term by term. For $R=|\xi|\ge2$,

\begin{equation}\label{eq:decaimiento-suma-q}
\begin{aligned}
|F(\xi)|&\le C(1+R)^{-\delta}+C\sum_{j\ge J}(2^j+R)^{-\delta}\\
&\le C(1+R)^{-\delta}\log(2+R).
\end{aligned}
\end{equation}

There are $O(\log(2+R))$ terms with $2^j\le R$, and the remaining terms are bounded by a geometric series with ratio $2^{-\delta}<1$. Increasing the constant, we obtain \eqref{eq:decaimiento-suma-q} also for $|\xi|<2$.
\emph{Case $q>2$, $\beta\ne1$.} Here $\delta=\beta$, and \eqref{eq:decaimiento-suma-q} gives the asserted decay estimate with a logarithmic loss.

\emph{Case $1<q<2$ (unweighted).} We start with $\gamma_0=0$, which is admissible since $|F|\le1$. If \eqref{eq:hipotesis-decaimiento-q} holds with $0\le\gamma<\beta=2/q$, then \eqref{eq:decaimiento-suma-q} and \eqref{eq:delta-decaimiento-q} imply that \eqref{eq:hipotesis-decaimiento-q} holds with any new exponent strictly less than $\delta=1+(2-q)\gamma/2$. Moreover,

\[
\delta-\gamma=1-\frac q2\gamma>0,\qquad
\beta-\delta=\frac{2-q}{2}(\beta-\gamma)>0.
\]

For instance, we may take the sequence

\[
\gamma_{j+1}=\tfrac12\left(\gamma_j+1+\tfrac{2-q}{2}\gamma_j\right),\qquad
\beta-\gamma_{j+1}=(1-q/4)(\beta-\gamma_j).
\]

At each step the logarithm in \eqref{eq:decaimiento-suma-q} is absorbed by the positive loss $\delta-\gamma_{j+1}$. Induction yields a constant for each $\gamma_j$. Since $\gamma_j\uparrow\beta$, for every $\varepsilon>0$ there is a finite index giving $|F(\xi)|\le C_{q,\varepsilon}(1+|\xi|)^{-\beta+\varepsilon}$.

\emph{Critical line $\beta=1$.} By Proposition~\ref{prop:uniforme-critica}, $F(\xi)=(1-e^{-2\pi i\xi})/(2\pi i\xi)$, with value one at zero. Hence $|F(\xi)|\le C(1+|\xi|)^{-1}$.
Optimality of the decay exponent follows from Proposition~\ref{prop:saturacion-q}, since
\[
 \limsup_{|\xi|\to\infty}|\xi|^\beta|F(\xi)|>0.
\]
\end{proof}

\subsection{Critical moments and interior regularity}

Pointwise decay with a loss in the exponent does not by itself determine the exact growth of higher-order critical moments. The localized estimates remove this loss for every finite moment, by interpolation for $q>2$ and by an iteration based on mixed coercivity for $1<q<2$.

\begin{proposition}[Critical moments of arbitrary order]\label{prop:momentos-todos-q}
If $(q,\alpha)\in\mathcal A$, then for each $0<p<\infty$ and all sufficiently large $T$,
\begin{equation}\label{eq:momentos-todos-q}
 \int_{1\le|\xi|\le T}|\xi|^{p\beta-1}|F(\xi)|^p\,\mathrm{d}\xi\asymp_{q,\alpha,p}\log T.
\end{equation}
More precisely, for $R\ge1$,
\begin{equation}\label{eq:momentos-corona-todos-q}
 \int_{R\le|\xi|<2R}|\xi|^{p\beta-1}|F(\xi)|^p\,\mathrm{d}\xi\le C_{q,\alpha,p}.
\end{equation}
\end{proposition}
\begin{proof}
The lower bound in \eqref{eq:momentos-todos-q} and both bounds for $0<p\le q$ follow from Proposition~\ref{prop:saturacion-q} and its proof. On the line $\beta=1$, which includes $q=2$, the sinc formula gives \eqref{eq:momentos-corona-todos-q} directly for all $p>0$. It remains to treat $p>q$ off the uniform line. Write $A_R=\{R\le|\xi|<2R\}$.

\emph{Case $q>2$, $\beta\ne1$.} We use the partition \eqref{eq:particion-frontera-q}. For each piece $\sigma_N=\phi(N\cdot)\mu$, Theorem~\ref{thm:reescalamiento-q} gives, with $p_*=q$ and $\delta=\beta$,
\[
 \|\widehat{\sigma_N}\|_{L^q(A_R)}\le C N^{1/q}(N+R)^{-\beta},\qquad
 \|\widehat{\sigma_N}\|_{L^\infty(A_R)}\le C(N+R)^{-\beta}.
\]
By the inequality $\|g\|_p\le\|g\|_\infty^{1-q/p}\|g\|_q^{q/p}$, we obtain $\|\widehat{\sigma_N}\|_{L^p(A_R)}\le C_p N^{1/p}(N+R)^{-\beta}$. The same bound holds for the reflected piece. For the interior piece $\psi\mu$, Lemma~\ref{lem:multiplicacion-local-q} and \eqref{eq:decaimiento-interior-q} give, by the same interpolation, $\|\widehat{\psi\mu}\|_{L^p(A_R)}\le C_{\psi,p}R^{-\beta}$.

Since $p>q>2$, we may apply the triangle inequality in $L^p(A_R)$ to the partial sums of \eqref{eq:particion-frontera-q} and pass to the limit using pointwise convergence (or Fatou's lemma). We obtain
\begin{align*}
 \|F\|_{L^p(A_R)}&\le C_p R^{-\beta}+C_p\sum_{2^j\le R}2^{j/p}R^{-\beta}
       +C_p\sum_{2^j>R}2^{j(1/p-\beta)}\\
 &\le C_pR^{1/p-\beta}.
\end{align*}
Here the sums are restricted to $j\ge J$; the first is a finite geometric sum with ratio greater than one and the second converges because $p\beta\ge q\beta=2+\alpha>1$. The comparability of $|\xi|$ and $R$ on $A_R$ gives \eqref{eq:momentos-corona-todos-q}.

\emph{Case $1<q<2$.} Here $\alpha=0$ and $\beta=2/q>1$. Denote by $H(p)$ the estimate
\[
 \int_{A_R}|F|^p\,\mathrm{d}\xi\le C_p R^{1-p\beta},\qquad R\ge1.
\]
Proposition~\ref{prop:cola-q} gives $H(q)$. We prove $H(p)\Rightarrow H(2p)$ for $p\ge q$. Assume $H(p)$ and set
\[
 t=2p,\qquad b=\frac{2-q}{2p},\qquad \frac1u=\frac12+b,\qquad
 \varepsilon=\frac1t-b=\frac{q-1}{2p}>0.
\]
In particular, $1<u<2<t$. Constants may depend on $q,p$ and the fixed cutoff profiles.

We again use \eqref{eq:particion-frontera-q}, with $N=2^j$, $j\ge J$. For a left endpoint piece $\sigma_N=\phi(N\cdot)\mu$, take $G_N,K_N$ from the proof of Theorem~\ref{thm:reescalamiento-q}, so that $\widehat{\sigma_N}=K_N*G_N$. If $R\ge16N$, write $A_R^*=\{R/2\le|\eta|\le4R\}$ and let $\mathbb E$ denote the average over $(n,\pm)$ with weights $a_{n,N}/2$. Set
\[
 D=F(\eta\pm n)-F(\eta),\qquad S=|F(\eta\pm n)|+|F(\eta)|.
\]
By \eqref{eq:coercividad-promediada-suave-q}, after changing $\eta$ to $\eta-n$ for the negative shift, and by $H(p)$, respectively,
\[
 \mathbb E\int_{A_R^*}S^{q-2}|D|^2\,\mathrm{d}\eta\le CNR^{-2},\qquad
 \mathbb E\int_{A_R^*}S^p\,\mathrm{d}\eta\le C_p R^{1-p\beta}.
\]
Indeed, $|\eta|$ and $|\eta\pm n|$ are comparable to $R$ and at least $4N$; the shifted annuli are covered by a fixed number of dyadic annuli. Since $G_N=-\mathbb E D$, Jensen's and H\"older's inequalities on the product of the annulus and the index space give
\[
 \begin{aligned}
 \|G_N\|_{L^u(A_R^*)}&\le
 \left(\mathbb E\int_{A_R^*} S^{q-2}|D|^2\,\mathrm{d}\eta\right)^{1/2}
 \left(\mathbb E\int_{A_R^*}S^p\,\mathrm{d}\eta\right)^b\\
 &\le C_p N^{1/2} R^{b-\beta}.
 \end{aligned}
\]
We use the common-zero convention for mixed coercivity and the identity $-1-(2-q)\beta/2=-\beta$. By \eqref{eq:nucleo-escala-q}, $\|K_N\|_v\le C_v N^{1/v-1}$; with $1+1/t=1/u+1/v$, Young's inequality gives
\[
 \|K_N*(G_N\mathbf1_{A_R^*})\|_{L^t(A_R)}
 \le C_p R^{1/t-\beta}(N/R)^\varepsilon.
\]

For frequencies $|\eta|<6N$, \eqref{eq:localizacion-baja-q} gives a pointwise bound $C_LN^{-\beta}(N/R)^L$ on $A_R$. This estimate, obtained by cancellation, requires no global pointwise bound at the exponent $\beta$. For $|\eta|\ge6N$, $\eta\notin A_R^*$, we have $|\xi-\eta|\ge R/2$ if $\xi\in A_R$. Estimates \eqref{eq:nucleo-escala-q} and \eqref{eq:promedio-cola-l1-q} give the same pointwise bound. Thus for $N\le R/16$,
\[
 \|\widehat{\sigma_N}\|_{L^t(A_R)}\le C_{p,L}R^{1/t-\beta}
 \big[(N/R)^\varepsilon+(N/R)^{L-\beta}\big].
\]
With $L>\beta$, both powers are positive, and summation over these dyadic scales gives a bound $C_pR^{1/t-\beta}$. If $N>R/16$, the upper bound for endpoint mass gives $\|\sigma_N\|_{\rm TV}\le CN^{-\beta}$. Hence $\|\widehat{\sigma_N}\|_{L^t(A_R)}\le C R^{1/t}N^{-\beta}$, and summation over the remaining scales gives the same order. Reflection gives identical estimates for the right endpoint pieces.

For the interior piece $\psi\mu$, write $\widehat{\psi\mu}=\widehat m*\Delta_1F$ with $m=\psi/(e^{-2\pi ix}-1)$ extended smoothly by zero, as in Lemma~\ref{lem:multiplicacion-local-q}. For $R\ge16$, \eqref{eq:coercividad-q} with $n=1$ and $H(p)$ give, by the same H\"older argument, $\|\Delta_1F\|_{L^u(A_R^*)}\le C_p R^{b-\beta}$. Young's inequality with the fixed kernel $\widehat m$ gives the same bound in $L^t(A_R)$ for the contribution of $A_R^*$. On its complement, $\Delta_1F\in L^1$ since $F\in L^1$ by Corollary~\ref{cor:cola-q}, and the rapid decay of $\widehat m$ gives a contribution $O_L(R^{1/t-L})$. Since $b<1/t$, we obtain $\|\widehat{\psi\mu}\|_{L^t(A_R)}\le C_p R^{1/t-\beta}$.

Summing the pieces by the triangle inequality in $L^t(A_R)$ and using convergence of the partition in total variation, we obtain $\|F\|_{L^t(A_R)}\le C_p R^{1/t-\beta}$. Bounded radii are covered by increasing the constant. This proves $H(2p)$. By induction, $H(2^j q)$ holds for every integer $j\ge0$; for any $p>0$, choose $P=2^j q\ge p$ and apply H\"older's inequality on $A_R$:
\[
 \int_{A_R}|F|^p\,\mathrm{d}\xi\le |A_R|^{1-p/P}
 \left(\int_{A_R}|F|^P\,\mathrm{d}\xi\right)^{p/P}
 \le C_p R^{1-p\beta}.
\]
This proves \eqref{eq:momentos-corona-todos-q} also for $1<q<2$.
Summing over dyadic annuli up to $T$ yields the upper bound in \eqref{eq:momentos-todos-q}.
\end{proof}

\begin{corollary}[Interior regularity for $1<q<2$]\label{cor:interior-subcuadratico-q}
If $1<q<2$ and $\alpha=0$, the density of $\mu_q$ satisfies $f_q\in H^s_{\mathrm{loc}}((0,1))$ for all $s<2/q$.
\end{corollary}
\begin{proof}
The density exists by Corollary~\ref{cor:absoluta-q}. By Theorem~\ref{thm:decaimiento-q}, assumption \eqref{eq:hipotesis-decaimiento-q} holds for every $0\le\gamma<\beta=2/q$. As in the first step of the proof of that theorem, the coercivity estimate \eqref{eq:coercividad-q} with $n=1$ and Lemma~\ref{lem:multiplicacion-local-q} give, for every $\psi\in C_c^\infty((0,1))$,
\[
 \int_{\mathbb R}(1+|\xi|)^{2+(2-q)\gamma}|\widehat{\psi\mu_q}(\xi)|^2\,\mathrm{d}\xi<\infty.
\]
Since $1+(2-q)\gamma/2\uparrow\beta$ as $\gamma$ tends to $\beta$, it suffices to choose $\gamma$ with $s<1+(2-q)\gamma/2$ and apply Plancherel's theorem in the sense of distributions. We do not claim either optimality of the interior regularity exponent or membership in the endpoint space $H^\beta_{\mathrm{loc}}$.
\end{proof}

\subsection{The Fourier spectrum of the equilibrium measure}

Fraser \cite[Section 1.2]{Fraser2024} introduces the Fourier spectrum of a finite measure $\nu$. In dimension one, for $s\ge0$, the spectral energies are defined by the following formulas (the first for $0<\theta\le1$):
\begin{align*}
 \mathcal J_{s,\theta}(\nu)&=\left(\int_{\mathbb R}|\widehat\nu(\xi)|^{2/\theta}|\xi|^{s/\theta-1}\,\mathrm{d}\xi\right)^\theta,\\
 \mathcal J_{s,0}(\nu)&=\sup_{\xi\in\mathbb R}|\widehat\nu(\xi)|^2|\xi|^s.
\end{align*}
The spectrum is $\dim_F^\theta\nu=\sup\{s\ge0:\mathcal J_{s,\theta}(\nu)<\infty\}$, with the convention that the supremum is zero if the set is empty. For measures, the spectrum is not capped at the ambient dimension. For $q\ge2$ the correspondence with our energy is exact:
\[
 \mathcal J_{2(1+\alpha)/q,\,2/q}(\nu)=\mathcal E_{q,\alpha}(\nu)^{2/q}.
\]
For $1<q<2$ this correspondence lies outside the range $[0,1]$ of the parameter $\theta$, but we can still determine the spectrum of the equilibrium measure.

\begin{theorem}[Constant spectrum and critical divergence]\label{thm:espectro-q}
For every $(q,\alpha)\in\mathcal A$,
\begin{equation}\label{eq:espectro-q}
 \dim_F^\theta\mu_{q,\alpha}=2\beta\quad(0\le\theta\le1),\qquad
 \mathcal J_{2\beta,\theta}(\mu_{q,\alpha})=\infty\quad(0<\theta\le1).
\end{equation}
On the line $\beta=1$, $\mathcal J_{2,0}(\mu)=\pi^{-2}$. Away from that line, we do not determine in general whether $\mathcal J_{2\beta,0}$ is finite.
\end{theorem}
\begin{proof}
By Theorem~\ref{thm:decaimiento-q}, for any $s$ with $0<s<2\beta$, we can choose $\varepsilon>0$ with $s<2(\beta-\varepsilon)$ and use the decay estimates to deduce

\[
\sup_\xi |F(\xi)|^2|\xi|^s<\infty,\qquad
\int_{\mathbb R}|F(\xi)|^{2/\theta}|\xi|^{s/\theta-1}\,\mathrm{d}\xi<\infty\quad(0<\theta\le1).
\]

Near the origin the second integrand is integrable because $s>0$ and $|F|\le1$; at infinity it is bounded by a power of the frequency with exponent strictly less than $-1$. This proves the lower bound $2\beta$ for the spectrum.
Proposition~\ref{prop:saturacion-q}, applied with $p=2/\theta$, gives critical divergence and, by comparison at high frequencies, divergence for $s>2\beta$ if $\theta>0$. For $\theta=0$ the upper bound follows from the optimality statement in Theorem~\ref{thm:decaimiento-q}. On the uniform line, the sinc formula in Proposition~\ref{prop:uniforme-critica} gives $\mathcal J_{2,0}(\mu)=\pi^{-2}$.
\end{proof}

\subsection{Convolution powers and Sobolev regularity}

\begin{corollary}[Spectrum and Sobolev threshold of convolution powers]\label{cor:sobolev-convoluciones-q}
For each integer $k\ge1$ and $s\in\mathbb R$,
\begin{align*}
 \dim_F^\theta(\mu^{*k})&=2k\beta\quad(0\le\theta\le1),\\
 \mathcal J_{2k\beta,\theta}(\mu^{*k})&=\infty\quad(0<\theta\le1),\\
 \mu^{*k}\in H^s(\mathbb R)&\quad\Longleftrightarrow\quad s<k\beta-\tfrac12.
\end{align*}
In particular, $\mu^{*k}$ has an $L^2$ density if and only if $k\beta>1/2$. Moreover, for all sufficiently large $T$,
\begin{equation}\label{eq:sobolev-critico-truncado-q}
 \int_{|\xi|\le T}(1+|\xi|^2)^{k\beta-1/2}|F(\xi)|^{2k}\,\mathrm{d}\xi\asymp_{q,\alpha,k}\log T.
\end{equation}
\end{corollary}
\begin{proof}
Since $\widehat{\mu^{*k}}=F^k$, Fraser's identity \cite[Lemma 6.2]{Fraser2024} gives
\[
 \dim_F^\theta(\mu^{*k})=k\dim_F^{\theta/k}\mu=2k\beta.
\]
For $\theta>0$, equality of the integrals in the corresponding energies gives $\mathcal J_{s,\theta}(\mu^{*k})=\mathcal J_{s/k,\theta/k}(\mu)^k$. Critical divergence then follows from Theorem~\ref{thm:espectro-q}. The squared Sobolev norm is $\int (1+|\xi|^2)^s|F|^{2k}\,\mathrm{d}\xi$; the low-frequency contribution is always finite. For $s=k\beta-1/2$ the high-frequency integral diverges by \eqref{eq:momento-critico-q} with $p=2k$, and for larger Sobolev exponents it diverges by comparison. For smaller Sobolev exponents the integral converges by Theorem~\ref{thm:decaimiento-q}, with a sufficiently small loss in the decay exponent. This also holds for negative indices in the sense of tempered distributions. The criterion for an $L^2$ density follows from Plancherel's theorem. For the truncated critical moment, the Sobolev weight is comparable to $|\xi|^{2k\beta-1}$ on $|\xi|\ge1$; Proposition~\ref{prop:momentos-todos-q} gives \eqref{eq:sobolev-critico-truncado-q}.
\end{proof}

For the classical problem $q=4$, $\alpha=0$, we obtain
\[
 \mu_{4,0}^{*k}\in\bigcap_{s<(k-1)/2} H^s(\mathbb R)\setminus H^{(k-1)/2}(\mathbb R).
\]
In particular, the autoconvolution of the extremal density belongs to every $H^s$ with $s<1/2$, but not to $H^{1/2}$.

\printbibliography
\end{document}